\documentclass[11pt,letterpaper]{article}
\usepackage[margin=1in]{geometry}
\usepackage{amsmath,amssymb,amsthm,booktabs,array,tabularx,microtype,xcolor}
\usepackage{subcaption}
\usepackage[section]{placeins}
\usepackage{algorithm,algpseudocode,alltt}
\usepackage{pgfplots}\pgfplotsset{compat=1.18}
\usetikzlibrary{arrows.meta,positioning}
\definecolor{win}{HTML}{1A9850}
\definecolor{loss}{HTML}{D73027}
\definecolor{pairhi}{HTML}{4575B4}

\usepackage[T1]{fontenc}
\usepackage{lmodern}
\usepackage{hyperref}

\hypersetup{colorlinks=true,linkcolor=blue!45!black,citecolor=blue!45!black,urlcolor=blue!45!black,pdftitle={Compensated Scaled-Givens QR for Linear Systems: Fast and stable in theory and practice, Lean verification, and rapid AI-assisted development}}
\newcommand{\norm}[1]{\left\lVert#1\right\rVert}
\newcommand{\RN}{\mathrm{fl}}
\newcommand{\FMA}{\operatorname{FMA}}
\newcommand{\FS}{\operatorname{FastTwoSum}}
\newcommand{\CMA}{\operatorname{CMA}}
\newcommand{\CQ}{\operatorname{CQ}}
\newcommand{\hi}{\mathrm{hi}}\newcommand{\lo}{\mathrm{lo}}
\newtheorem{theorem}{Theorem}
\newtheorem{corollary}{Corollary}
\theoremstyle{remark}
\newtheorem{remark}{Remark}
\theoremstyle{plain}
\title{Compensated Scaled-Givens QR for Linear Systems: Fast and stable in theory and practice, Lean verification, and rapid AI-assisted development}
\author{Xinjie He\thanks{University of California, Los Angeles (UCLA).}\ \thanks{Co-first authors.}
\and Hyunsik Chae\footnotemark[1]\ \footnotemark[2]
\and Ernest K. Ryu\footnotemark[1]\ \thanks{Corresponding author.}}
\date{}
\begin{document}
\maketitle
\vspace{-1.7em}
\begin{abstract}
Linear systems $Ax=b$ are usually solved by Gaussian elimination (LU). Another standard method is QR factorization, which costs about twice as much but is more reliable. We present a compensated scaled-Givens QR solver that improves on standard QR-based solvers in four respects. (i) Faster in practice: on the Apple M4 Pro where the solver was developed, it is on average 1.4 times faster than LAPACK QR in float32 and 1.5 times faster in float64. (ii) No slower in theory: its leading cost is $\frac{2}{3}n^3$ operations, counting each fused multiply-add as one, the same as Householder QR. (iii) More accurate in practice: on the Apple M4 Pro, its forward errors are on average 57 times smaller (float32) and 13 times smaller (float64) than those of LAPACK QR, and 25 and 18 times smaller than those of Gaussian elimination (LU). (iv) More accurate in theory: we prove a fully explicit forward-error bound of $4nuK/(1-4nuK)$; to leading order, the error is $2nuK$, whereas the best published bounds are about $23nuK$ for Givens QR and $6n^2uK$ for Householder QR. The error analysis is formally verified in Lean. This work demonstrates that, with AI assistance, we can jointly optimize a numerical algorithm, its low-level implementation, and its stability proof to improve its speed and accuracy, both in theory and in practice.
\end{abstract}
\section{Introduction}
For dense linear systems $Ax=b$, LU factorization with partial pivoting is usually less expensive than QR, but its error bounds depend on an extra growth factor. QR offers stability guarantees without this growth factor, at a higher arithmetic cost~\cite{higham,lapack}.

Compensated arithmetic stores a value as a pair of floating-point numbers: a main component and a correction that retains its rounding error~\cite{oro}. Our solver builds on scaled-Givens QR and applies compensated arithmetic to a few of its operations. This leaves its leading cost unchanged while improving its accuracy in both theory and practice.

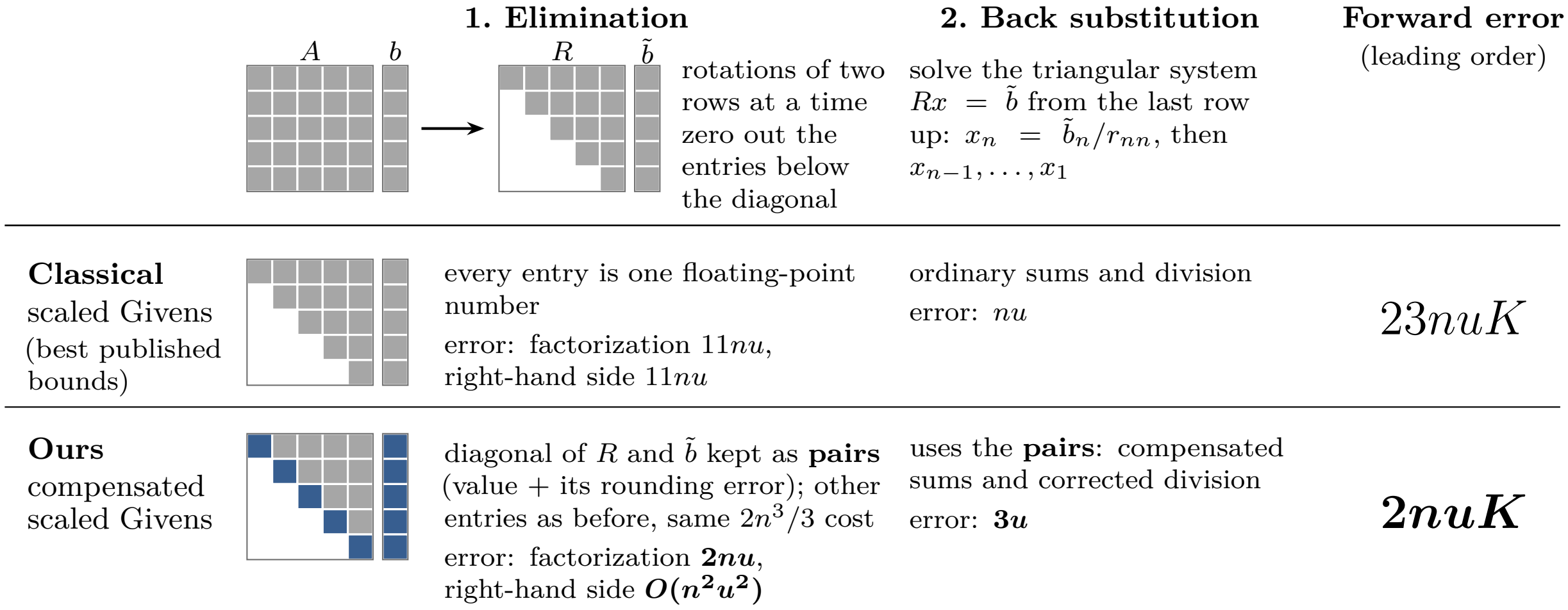
\begin{figure}[htbp]
\centering
\begingroup
\def\s{0.26}
\newcommand{\mcell}[3]{%
  \ifcase#3 \relax%
  \or \fill[black!35] ({#1},{#2}) rectangle ++(\s,-\s);%
  \or \fill[pairhi!80!black] ({#1},{#2}) rectangle ++(\s,-\s);%
  \fi
  \draw[white,line width=0.6pt] ({#1},{#2}) rectangle ++(\s,-\s);}
\newcommand{\mat}[3]{%
  \foreach \i in {1,...,5}{%
    \foreach \j in {1,...,5}{%
      \pgfmathtruncatemacro\k{#3==0 ? 1 : (\j<\i ? 0 : ((#3==2 && \i==\j) ? 2 : 1))}%
      \mcell{#1+(\j-1)*\s}{#2-(\i-1)*\s}{\k}}%
    \pgfmathtruncatemacro\k{#3==2 ? 2 : 1}%
    \mcell{#1+5*\s+0.1}{#2-(\i-1)*\s}{\k}}%
  \draw[black!55,line width=0.4pt] ({#1},{#2}) rectangle ++({5*\s},{-5*\s});%
  \draw[black!55,line width=0.4pt] ({#1+5*\s+0.1},{#2}) rectangle ++(\s,{-5*\s});}
\begin{tikzpicture}[
  hd/.style={font=\footnotesize\bfseries,anchor=north,align=center},
  txt/.style={font=\scriptsize,anchor=north west,align=left,execute at begin node={\hyphenpenalty=10000\exhyphenpenalty=10000}},
  arr/.style={-{Stealth[length=1.8mm]},thick,black}]
\node[hd] at (5.9,0) {1.\ Elimination};
\node[hd] at (11.3,0) {2.\ Back substitution};
\node[hd] at (14.95,0) {Forward error\\ \scriptsize\mdseries (leading order)};
\mat{2.5}{-0.75}{0}
\node[font=\scriptsize] at ({2.5+2.5*\s},-0.6) {$A$};
\node[font=\scriptsize] at ({2.6+5.5*\s},-0.6) {$b$};
\draw[arr] (4.3,{-0.75-2.5*\s}) -- (4.95,{-0.75-2.5*\s});
\mat{5.1}{-0.75}{1}
\node[font=\scriptsize] at ({5.1+2.5*\s},-0.6) {$R$};
\node[font=\scriptsize] at ({5.2+5.5*\s},-0.6) {$\tilde b$};
\node[txt,text width=2.1cm] at (6.85,-0.55) {rotations of two rows at a time zero out the entries below the diagonal};
\node[txt,text width=4.2cm] at (9.2,-0.55) {solve the triangular system $Rx=\tilde b$ from the last row up: $x_n=\tilde b_n/r_{nn}$, then $x_{n-1},\dots,x_1$};
\draw[line width=0.5pt] (0,-2.4) -- (16.05,-2.4);
\node[txt,text width=2.2cm] at (0.1,-2.65) {\footnotesize\textbf{Classical}\\ \footnotesize scaled Givens\\[1pt] \scriptsize (best published bounds)};
\mat{2.5}{-2.75}{1}
\node[txt,text width=4.5cm] at (4.4,-2.65) {every entry is one floating-point number\\[2pt]
  error: factorization $11nu$, right-hand side $11nu$};
\node[txt,text width=4.2cm] at (9.2,-2.65) {ordinary sums and division\\[2pt] error: $nu$};
\node[font=\Large] at (14.95,-3.35) {$23nuK$};
\draw[line width=0.4pt] (0,-4.275) -- (16.05,-4.275);
\node[txt,text width=2.2cm] at (0.1,-4.45) {\footnotesize\textbf{Ours}\\ \footnotesize compensated\\ \footnotesize scaled Givens};
\mat{2.5}{-4.55}{2}
\node[txt,text width=4.5cm] at (4.4,-4.45) {diagonal of $R$ and $\tilde b$ kept as \textbf{pairs}
  (value $+$ its rounding error); other entries as before, same $2n^3/3$ cost\\[2pt]
  error: factorization {\boldmath$2nu$}, right-hand side {\boldmath$O(n^2u^2)$}};
\node[txt,text width=4.2cm] at (9.2,-4.45) {uses the \textbf{pairs}: compensated sums and corrected division\\[2pt]
  error: {\boldmath$3u$}};
\node[font=\Large\boldmath] at (14.95,-5.35) {$2nuK$};
\end{tikzpicture}
\endgroup
\caption{Our solver compared with classical scaled Givens, step by step. Blue cells are compensated pairs. The bounds for classical scaled Givens are the best published ones; see details in Table~\ref{tab:intro-error}.}\label{fig:overview}
\end{figure}

Figure~\ref{fig:overview} summarizes the method. Our solver follows the same steps as classical scaled-Givens QR: square-root-free rotations reduce $A$ to upper triangular form, the same rotations are applied to $b$, and back substitution solves the resulting triangular system. The difference is in what is stored: the diagonal entries and the right-hand side are kept as compensated pairs, while all other entries remain single floating-point numbers, updated with one FMA per rotation. Since only $2n$ entries are stored as compensated pairs, the extra work is $O(n^2)$, and back substitution uses the pairs to reduce its error to $3u$.

We developed the solver and tuned its performance on an Apple M4 Pro. We tested it on 48 problems covering random dense, well-conditioned, and classical structured matrices, at four sizes from $n=1025$ to $5777$ in float32 and float64 (Table~\ref{tab:test-matrices}). Compared with standard QR-based solvers, our solver is:

\begin{enumerate}
\item \textbf{Faster in practice.} For each test problem, we select the fastest LAPACK Householder QR configuration as the baseline. On the Apple M4 Pro, our solver is faster than this baseline on 41 of the 48 test problems, and on average 1.4 times faster (float32) and 1.5 times faster (float64). See Figure~\ref{fig:intro-speed} for the speed comparison on each problem.
\par\medskip\noindent\begin{minipage}{\linewidth}
\centering
{\small\textbf{6 matrix families $\times$ 4 sizes $\times$ 2 precisions $=$ 48 test problems}}\\[4pt]
\begin{tikzpicture}
\node[anchor=south,font=\small\bfseries] at (2.600,0.550) {float32};
\node[font=\scriptsize] at (0.650,0.220) {$n=1025$};
\node[font=\scriptsize] at (1.950,0.220) {$n=2400$};
\node[font=\scriptsize] at (3.250,0.220) {$n=4097$};
\node[font=\scriptsize] at (4.550,0.220) {$n=5777$};
\node[anchor=east,font=\footnotesize] at (-0.100,-0.260) {Gaussian};
\filldraw[fill=win!41!white,draw=white,line width=1pt] (0.000,-0.520) rectangle ++(1.3,0.52);
\node[font=\scriptsize] at (0.650,-0.260) {1.24$\times$};
\filldraw[fill=win!34!white,draw=white,line width=1pt] (1.300,-0.520) rectangle ++(1.3,0.52);
\node[font=\scriptsize] at (1.950,-0.260) {1.08$\times$};
\filldraw[fill=win!32!white,draw=white,line width=1pt] (2.600,-0.520) rectangle ++(1.3,0.52);
\node[font=\scriptsize] at (3.250,-0.260) {1.04$\times$};
\filldraw[fill=loss!32!white,draw=white,line width=1pt] (3.900,-0.520) rectangle ++(1.3,0.52);
\node[font=\scriptsize] at (4.550,-0.260) {0.96$\times$};
\node[anchor=east,font=\footnotesize] at (-0.100,-0.780) {Rademacher};
\filldraw[fill=win!41!white,draw=white,line width=1pt] (0.000,-1.040) rectangle ++(1.3,0.52);
\node[font=\scriptsize] at (0.650,-0.780) {1.25$\times$};
\filldraw[fill=win!34!white,draw=white,line width=1pt] (1.300,-1.040) rectangle ++(1.3,0.52);
\node[font=\scriptsize] at (1.950,-0.780) {1.08$\times$};
\filldraw[fill=win!31!white,draw=white,line width=1pt] (2.600,-1.040) rectangle ++(1.3,0.52);
\node[font=\scriptsize] at (3.250,-0.780) {1.03$\times$};
\filldraw[fill=loss!31!white,draw=white,line width=1pt] (3.900,-1.040) rectangle ++(1.3,0.52);
\node[font=\scriptsize] at (4.550,-0.780) {0.99$\times$};
\node[anchor=east,font=\footnotesize] at (-0.100,-1.300) {Dense dominant};
\filldraw[fill=win!41!white,draw=white,line width=1pt] (0.000,-1.560) rectangle ++(1.3,0.52);
\node[font=\scriptsize] at (0.650,-1.300) {1.25$\times$};
\filldraw[fill=win!34!white,draw=white,line width=1pt] (1.300,-1.560) rectangle ++(1.3,0.52);
\node[font=\scriptsize] at (1.950,-1.300) {1.09$\times$};
\filldraw[fill=win!32!white,draw=white,line width=1pt] (2.600,-1.560) rectangle ++(1.3,0.52);
\node[font=\scriptsize] at (3.250,-1.300) {1.05$\times$};
\filldraw[fill=loss!33!white,draw=white,line width=1pt] (3.900,-1.560) rectangle ++(1.3,0.52);
\node[font=\scriptsize] at (4.550,-1.300) {0.95$\times$};
\node[anchor=east,font=\footnotesize] at (-0.100,-1.820) {Band dominant};
\filldraw[fill=win!35!white,draw=white,line width=1pt] (0.000,-2.080) rectangle ++(1.3,0.52);
\node[font=\scriptsize] at (0.650,-1.820) {1.10$\times$};
\filldraw[fill=win!46!white,draw=white,line width=1pt] (1.300,-2.080) rectangle ++(1.3,0.52);
\node[font=\scriptsize] at (1.950,-1.820) {1.37$\times$};
\filldraw[fill=win!41!white,draw=white,line width=1pt] (2.600,-2.080) rectangle ++(1.3,0.52);
\node[font=\scriptsize] at (3.250,-1.820) {1.25$\times$};
\filldraw[fill=win!42!white,draw=white,line width=1pt] (3.900,-2.080) rectangle ++(1.3,0.52);
\node[font=\scriptsize] at (4.550,-1.820) {1.27$\times$};
\node[anchor=east,font=\footnotesize] at (-0.100,-2.340) {Grcar};
\filldraw[fill=win!35!white,draw=white,line width=1pt] (0.000,-2.600) rectangle ++(1.3,0.52);
\node[font=\scriptsize] at (0.650,-2.340) {1.10$\times$};
\filldraw[fill=win!64!white,draw=white,line width=1pt] (1.300,-2.600) rectangle ++(1.3,0.52);
\node[font=\scriptsize] at (1.950,-2.340) {1.98$\times$};
\filldraw[fill=win!74!white,draw=white,line width=1pt] (2.600,-2.600) rectangle ++(1.3,0.52);
\node[font=\scriptsize] at (3.250,-2.340) {2.4$\times$};
\filldraw[fill=win!85!white,draw=white,line width=1pt] (3.900,-2.600) rectangle ++(1.3,0.52);
\node[font=\scriptsize] at (4.550,-2.340) {3.2$\times$};
\node[anchor=east,font=\footnotesize] at (-0.100,-2.860) {Wilkinson};
\filldraw[fill=win!67!white,draw=white,line width=1pt] (0.000,-3.120) rectangle ++(1.3,0.52);
\node[font=\scriptsize] at (0.650,-2.860) {2.1$\times$};
\filldraw[fill=win!69!white,draw=white,line width=1pt] (1.300,-3.120) rectangle ++(1.3,0.52);
\node[font=\scriptsize] at (1.950,-2.860) {2.2$\times$};
\filldraw[fill=win!80!white,draw=white,line width=1pt] (2.600,-3.120) rectangle ++(1.3,0.52);
\node[font=\scriptsize] at (3.250,-2.860) {2.7$\times$};
\filldraw[fill=win!85!white,draw=white,line width=1pt] (3.900,-3.120) rectangle ++(1.3,0.52);
\node[font=\scriptsize] at (4.550,-2.860) {3.4$\times$};
\node[anchor=south,font=\small\bfseries] at (8.300,0.550) {float64};
\node[font=\scriptsize] at (6.350,0.220) {$n=1025$};
\node[font=\scriptsize] at (7.650,0.220) {$n=2400$};
\node[font=\scriptsize] at (8.950,0.220) {$n=4097$};
\node[font=\scriptsize] at (10.250,0.220) {$n=5777$};
\filldraw[fill=win!47!white,draw=white,line width=1pt] (5.700,-0.520) rectangle ++(1.3,0.52);
\node[font=\scriptsize] at (6.350,-0.260) {1.40$\times$};
\filldraw[fill=win!32!white,draw=white,line width=1pt] (7.000,-0.520) rectangle ++(1.3,0.52);
\node[font=\scriptsize] at (7.650,-0.260) {1.04$\times$};
\filldraw[fill=win!30!white,draw=white,line width=1pt] (8.300,-0.520) rectangle ++(1.3,0.52);
\node[font=\scriptsize] at (8.950,-0.260) {1.01$\times$};
\filldraw[fill=loss!36!white,draw=white,line width=1pt] (9.600,-0.520) rectangle ++(1.3,0.52);
\node[font=\scriptsize] at (10.250,-0.260) {0.89$\times$};
\filldraw[fill=win!45!white,draw=white,line width=1pt] (5.700,-1.040) rectangle ++(1.3,0.52);
\node[font=\scriptsize] at (6.350,-0.780) {1.36$\times$};
\filldraw[fill=loss!30!white,draw=white,line width=1pt] (7.000,-1.040) rectangle ++(1.3,0.52);
\node[font=\scriptsize] at (7.650,-0.780) {0.998$\times$};
\filldraw[fill=win!31!white,draw=white,line width=1pt] (8.300,-1.040) rectangle ++(1.3,0.52);
\node[font=\scriptsize] at (8.950,-0.780) {1.01$\times$};
\filldraw[fill=loss!36!white,draw=white,line width=1pt] (9.600,-1.040) rectangle ++(1.3,0.52);
\node[font=\scriptsize] at (10.250,-0.780) {0.89$\times$};
\filldraw[fill=win!46!white,draw=white,line width=1pt] (5.700,-1.560) rectangle ++(1.3,0.52);
\node[font=\scriptsize] at (6.350,-1.300) {1.37$\times$};
\filldraw[fill=win!34!white,draw=white,line width=1pt] (7.000,-1.560) rectangle ++(1.3,0.52);
\node[font=\scriptsize] at (7.650,-1.300) {1.09$\times$};
\filldraw[fill=win!31!white,draw=white,line width=1pt] (8.300,-1.560) rectangle ++(1.3,0.52);
\node[font=\scriptsize] at (8.950,-1.300) {1.01$\times$};
\filldraw[fill=loss!35!white,draw=white,line width=1pt] (9.600,-1.560) rectangle ++(1.3,0.52);
\node[font=\scriptsize] at (10.250,-1.300) {0.91$\times$};
\filldraw[fill=win!45!white,draw=white,line width=1pt] (5.700,-2.080) rectangle ++(1.3,0.52);
\node[font=\scriptsize] at (6.350,-1.820) {1.36$\times$};
\filldraw[fill=win!51!white,draw=white,line width=1pt] (7.000,-2.080) rectangle ++(1.3,0.52);
\node[font=\scriptsize] at (7.650,-1.820) {1.53$\times$};
\filldraw[fill=win!46!white,draw=white,line width=1pt] (8.300,-2.080) rectangle ++(1.3,0.52);
\node[font=\scriptsize] at (8.950,-1.820) {1.37$\times$};
\filldraw[fill=win!42!white,draw=white,line width=1pt] (9.600,-2.080) rectangle ++(1.3,0.52);
\node[font=\scriptsize] at (10.250,-1.820) {1.28$\times$};
\filldraw[fill=win!62!white,draw=white,line width=1pt] (5.700,-2.600) rectangle ++(1.3,0.52);
\node[font=\scriptsize] at (6.350,-2.340) {1.89$\times$};
\filldraw[fill=win!58!white,draw=white,line width=1pt] (7.000,-2.600) rectangle ++(1.3,0.52);
\node[font=\scriptsize] at (7.650,-2.340) {1.75$\times$};
\filldraw[fill=win!79!white,draw=white,line width=1pt] (8.300,-2.600) rectangle ++(1.3,0.52);
\node[font=\scriptsize] at (8.950,-2.340) {2.7$\times$};
\filldraw[fill=win!85!white,draw=white,line width=1pt] (9.600,-2.600) rectangle ++(1.3,0.52);
\node[font=\scriptsize] at (10.250,-2.340) {3.4$\times$};
\filldraw[fill=win!69!white,draw=white,line width=1pt] (5.700,-3.120) rectangle ++(1.3,0.52);
\node[font=\scriptsize] at (6.350,-2.860) {2.2$\times$};
\filldraw[fill=win!65!white,draw=white,line width=1pt] (7.000,-3.120) rectangle ++(1.3,0.52);
\node[font=\scriptsize] at (7.650,-2.860) {2.0$\times$};
\filldraw[fill=win!85!white,draw=white,line width=1pt] (8.300,-3.120) rectangle ++(1.3,0.52);
\node[font=\scriptsize] at (8.950,-2.860) {3.4$\times$};
\filldraw[fill=win!85!white,draw=white,line width=1pt] (9.600,-3.120) rectangle ++(1.3,0.52);
\node[font=\scriptsize] at (10.250,-2.860) {4.3$\times$};
\end{tikzpicture}

\captionof{figure}{Speedup of our solver over the fastest QR configuration on the Apple M4 Pro (Section~\ref{sec:performance}). Green: faster; red: slower.}\label{fig:intro-speed}
\end{minipage}\par\medskip

\item \textbf{No slower in theory.} Solving $Ax=b$ requires $\frac23n^3+O(n^2)$ arithmetic operations, counting each fused multiply-add (FMA) as one operation. This matches the leading cost of Householder QR and classical scaled Givens; compensation adds only $O(n^2)$ work. See Table~\ref{tab:qr-arithmetic} for the cost comparison with other QR-based solvers.
\par\medskip\noindent\begin{minipage}{\linewidth}
\centering\small
\begin{tabular}{@{}lc@{}}\toprule
QR-based solver & Leading operations\\\midrule
Ordinary normalized Givens & $4n^3/3$\\
Scaled Givens & $2n^3/3$\\
\textbf{Compensated scaled Givens (ours)} & $\boldsymbol{2n^3/3}$\\
Householder QR & $2n^3/3$\\\bottomrule
\end{tabular}

\captionof{table}{Leading arithmetic costs of QR-based solvers for a dense real $n\times n$ system $Ax=b$, with each FMA counted as one operation.}
\label{tab:qr-arithmetic}
\end{minipage}\par\medskip

\item \textbf{More accurate in practice.} On the Apple M4 Pro, our solver has smaller forward errors than LAPACK Householder QR with default settings on 43 of the 48 test problems, and smaller errors than LU with partial pivoting on all 40 problems where LU succeeds. The exceptions are float32 problems that do not satisfy the condition $4nuK<1$ required by our error bound. See Figure~\ref{fig:intro-accuracy} for the accuracy comparison on each problem.
\par\medskip\noindent\begin{minipage}{\linewidth}
\centering
\begin{tikzpicture}
\node[anchor=south,font=\small\bfseries] at (2.600,0.550) {vs QR, float32};
\node[font=\scriptsize] at (0.650,0.220) {$n=1025$};
\node[font=\scriptsize] at (1.950,0.220) {$n=2400$};
\node[font=\scriptsize] at (3.250,0.220) {$n=4097$};
\node[font=\scriptsize] at (4.550,0.220) {$n=5777$};
\node[anchor=east,font=\footnotesize] at (-0.100,-0.260) {Gaussian};
\filldraw[fill=loss!33!white,draw=white,line width=1pt] (0.000,-0.520) rectangle ++(1.3,0.52);
\node[font=\scriptsize] at (0.650,-0.260) {0.70$\times$};
\filldraw[fill=loss!30!white,draw=white,line width=1pt] (1.300,-0.520) rectangle ++(1.3,0.52);
\node[font=\scriptsize] at (1.950,-0.260) {0.996$\times$};
\filldraw[fill=loss!32!white,draw=white,line width=1pt] (2.600,-0.520) rectangle ++(1.3,0.52);
\node[font=\scriptsize] at (3.250,-0.260) {0.73$\times$};
\filldraw[fill=win!34!white,draw=white,line width=1pt] (3.900,-0.520) rectangle ++(1.3,0.52);
\node[font=\scriptsize] at (4.550,-0.260) {1.68$\times$};
\node[anchor=east,font=\footnotesize] at (-0.100,-0.780) {Rademacher};
\filldraw[fill=loss!35!white,draw=white,line width=1pt] (0.000,-1.040) rectangle ++(1.3,0.52);
\node[font=\scriptsize] at (0.650,-0.780) {0.54$\times$};
\filldraw[fill=win!38!white,draw=white,line width=1pt] (1.300,-1.040) rectangle ++(1.3,0.52);
\node[font=\scriptsize] at (1.950,-0.780) {2.9$\times$};
\filldraw[fill=win!36!white,draw=white,line width=1pt] (2.600,-1.040) rectangle ++(1.3,0.52);
\node[font=\scriptsize] at (3.250,-0.780) {2.1$\times$};
\filldraw[fill=loss!32!white,draw=white,line width=1pt] (3.900,-1.040) rectangle ++(1.3,0.52);
\node[font=\scriptsize] at (4.550,-0.780) {0.79$\times$};
\node[anchor=east,font=\footnotesize] at (-0.100,-1.300) {Dense dominant};
\filldraw[fill=win!65!white,draw=white,line width=1pt] (0.000,-1.560) rectangle ++(1.3,0.52);
\node[font=\scriptsize] at (0.650,-1.300) {82$\times$};
\filldraw[fill=win!85!white,draw=white,line width=1pt] (1.300,-1.560) rectangle ++(1.3,0.52);
\node[font=\scriptsize] at (1.950,-1.300) {2{,}900$\times$};
\filldraw[fill=win!77!white,draw=white,line width=1pt] (2.600,-1.560) rectangle ++(1.3,0.52);
\node[font=\scriptsize] at (3.250,-1.300) {378$\times$};
\filldraw[fill=win!76!white,draw=white,line width=1pt] (3.900,-1.560) rectangle ++(1.3,0.52);
\node[font=\scriptsize] at (4.550,-1.300) {342$\times$};
\node[anchor=east,font=\footnotesize] at (-0.100,-1.820) {Band dominant};
\filldraw[fill=win!85!white,draw=white,line width=1pt] (0.000,-2.080) rectangle ++(1.3,0.52);
\node[font=\scriptsize] at (0.650,-1.820) {\textbf{exact}};
\filldraw[fill=win!85!white,draw=white,line width=1pt] (1.300,-2.080) rectangle ++(1.3,0.52);
\node[font=\scriptsize] at (1.950,-1.820) {3{,}800$\times$};
\filldraw[fill=win!85!white,draw=white,line width=1pt] (2.600,-2.080) rectangle ++(1.3,0.52);
\node[font=\scriptsize] at (3.250,-1.820) {2{,}100$\times$};
\filldraw[fill=win!85!white,draw=white,line width=1pt] (3.900,-2.080) rectangle ++(1.3,0.52);
\node[font=\scriptsize] at (4.550,-1.820) {1{,}800$\times$};
\node[anchor=east,font=\footnotesize] at (-0.100,-2.340) {Grcar};
\filldraw[fill=win!41!white,draw=white,line width=1pt] (0.000,-2.600) rectangle ++(1.3,0.52);
\node[font=\scriptsize] at (0.650,-2.340) {4.0$\times$};
\filldraw[fill=win!41!white,draw=white,line width=1pt] (1.300,-2.600) rectangle ++(1.3,0.52);
\node[font=\scriptsize] at (1.950,-2.340) {3.8$\times$};
\filldraw[fill=win!41!white,draw=white,line width=1pt] (2.600,-2.600) rectangle ++(1.3,0.52);
\node[font=\scriptsize] at (3.250,-2.340) {3.9$\times$};
\filldraw[fill=win!40!white,draw=white,line width=1pt] (3.900,-2.600) rectangle ++(1.3,0.52);
\node[font=\scriptsize] at (4.550,-2.340) {3.7$\times$};
\node[anchor=east,font=\footnotesize] at (-0.100,-2.860) {Wilkinson};
\filldraw[fill=win!85!white,draw=white,line width=1pt] (0.000,-3.120) rectangle ++(1.3,0.52);
\node[font=\scriptsize] at (0.650,-2.860) {2{,}500$\times$};
\filldraw[fill=win!85!white,draw=white,line width=1pt] (1.300,-3.120) rectangle ++(1.3,0.52);
\node[font=\scriptsize] at (1.950,-2.860) {16{,}000$\times$};
\filldraw[fill=win!85!white,draw=white,line width=1pt] (2.600,-3.120) rectangle ++(1.3,0.52);
\node[font=\scriptsize] at (3.250,-2.860) {51{,}000$\times$};
\filldraw[fill=win!85!white,draw=white,line width=1pt] (3.900,-3.120) rectangle ++(1.3,0.52);
\node[font=\scriptsize] at (4.550,-2.860) {46{,}000$\times$};
\node[anchor=south,font=\small\bfseries] at (8.300,0.550) {vs QR, float64};
\node[font=\scriptsize] at (6.350,0.220) {$n=1025$};
\node[font=\scriptsize] at (7.650,0.220) {$n=2400$};
\node[font=\scriptsize] at (8.950,0.220) {$n=4097$};
\node[font=\scriptsize] at (10.250,0.220) {$n=5777$};
\filldraw[fill=win!47!white,draw=white,line width=1pt] (5.700,-0.520) rectangle ++(1.3,0.52);
\node[font=\scriptsize] at (6.350,-0.260) {8.1$\times$};
\filldraw[fill=win!38!white,draw=white,line width=1pt] (7.000,-0.520) rectangle ++(1.3,0.52);
\node[font=\scriptsize] at (7.650,-0.260) {2.6$\times$};
\filldraw[fill=win!42!white,draw=white,line width=1pt] (8.300,-0.520) rectangle ++(1.3,0.52);
\node[font=\scriptsize] at (8.950,-0.260) {4.8$\times$};
\filldraw[fill=win!33!white,draw=white,line width=1pt] (9.600,-0.520) rectangle ++(1.3,0.52);
\node[font=\scriptsize] at (10.250,-0.260) {1.39$\times$};
\filldraw[fill=win!36!white,draw=white,line width=1pt] (5.700,-1.040) rectangle ++(1.3,0.52);
\node[font=\scriptsize] at (6.350,-0.780) {2.2$\times$};
\filldraw[fill=win!37!white,draw=white,line width=1pt] (7.000,-1.040) rectangle ++(1.3,0.52);
\node[font=\scriptsize] at (7.650,-0.780) {2.4$\times$};
\filldraw[fill=win!42!white,draw=white,line width=1pt] (8.300,-1.040) rectangle ++(1.3,0.52);
\node[font=\scriptsize] at (8.950,-0.780) {4.6$\times$};
\filldraw[fill=win!34!white,draw=white,line width=1pt] (9.600,-1.040) rectangle ++(1.3,0.52);
\node[font=\scriptsize] at (10.250,-0.780) {1.71$\times$};
\filldraw[fill=win!69!white,draw=white,line width=1pt] (5.700,-1.560) rectangle ++(1.3,0.52);
\node[font=\scriptsize] at (6.350,-1.300) {139$\times$};
\filldraw[fill=win!71!white,draw=white,line width=1pt] (7.000,-1.560) rectangle ++(1.3,0.52);
\node[font=\scriptsize] at (7.650,-1.300) {173$\times$};
\filldraw[fill=win!73!white,draw=white,line width=1pt] (8.300,-1.560) rectangle ++(1.3,0.52);
\node[font=\scriptsize] at (8.950,-1.300) {218$\times$};
\filldraw[fill=win!73!white,draw=white,line width=1pt] (9.600,-1.560) rectangle ++(1.3,0.52);
\node[font=\scriptsize] at (10.250,-1.300) {219$\times$};
\filldraw[fill=win!85!white,draw=white,line width=1pt] (5.700,-2.080) rectangle ++(1.3,0.52);
\node[font=\scriptsize] at (6.350,-1.820) {\textbf{exact}};
\filldraw[fill=win!85!white,draw=white,line width=1pt] (7.000,-2.080) rectangle ++(1.3,0.52);
\node[font=\scriptsize] at (7.650,-1.820) {\textbf{exact}};
\filldraw[fill=win!85!white,draw=white,line width=1pt] (8.300,-2.080) rectangle ++(1.3,0.52);
\node[font=\scriptsize] at (8.950,-1.820) {\textbf{exact}};
\filldraw[fill=win!85!white,draw=white,line width=1pt] (9.600,-2.080) rectangle ++(1.3,0.52);
\node[font=\scriptsize] at (10.250,-1.820) {\textbf{exact}};
\filldraw[fill=win!52!white,draw=white,line width=1pt] (5.700,-2.600) rectangle ++(1.3,0.52);
\node[font=\scriptsize] at (6.350,-2.340) {15$\times$};
\filldraw[fill=win!52!white,draw=white,line width=1pt] (7.000,-2.600) rectangle ++(1.3,0.52);
\node[font=\scriptsize] at (7.650,-2.340) {16$\times$};
\filldraw[fill=win!52!white,draw=white,line width=1pt] (8.300,-2.600) rectangle ++(1.3,0.52);
\node[font=\scriptsize] at (8.950,-2.340) {16$\times$};
\filldraw[fill=win!52!white,draw=white,line width=1pt] (9.600,-2.600) rectangle ++(1.3,0.52);
\node[font=\scriptsize] at (10.250,-2.340) {16$\times$};
\filldraw[fill=win!85!white,draw=white,line width=1pt] (5.700,-3.120) rectangle ++(1.3,0.52);
\node[font=\scriptsize] at (6.350,-2.860) {\textbf{exact}};
\filldraw[fill=win!85!white,draw=white,line width=1pt] (7.000,-3.120) rectangle ++(1.3,0.52);
\node[font=\scriptsize] at (7.650,-2.860) {\textbf{exact}};
\filldraw[fill=win!85!white,draw=white,line width=1pt] (8.300,-3.120) rectangle ++(1.3,0.52);
\node[font=\scriptsize] at (8.950,-2.860) {\textbf{exact}};
\filldraw[fill=win!85!white,draw=white,line width=1pt] (9.600,-3.120) rectangle ++(1.3,0.52);
\node[font=\scriptsize] at (10.250,-2.860) {\textbf{exact}};
\node[anchor=south,font=\small\bfseries] at (2.600,-4.070) {vs LU, float32};
\node[font=\scriptsize] at (0.650,-4.400) {$n=1025$};
\node[font=\scriptsize] at (1.950,-4.400) {$n=2400$};
\node[font=\scriptsize] at (3.250,-4.400) {$n=4097$};
\node[font=\scriptsize] at (4.550,-4.400) {$n=5777$};
\node[anchor=east,font=\footnotesize] at (-0.100,-4.880) {Gaussian};
\filldraw[fill=win!39!white,draw=white,line width=1pt] (0.000,-5.140) rectangle ++(1.3,0.52);
\node[font=\scriptsize] at (0.650,-4.880) {3.1$\times$};
\filldraw[fill=win!47!white,draw=white,line width=1pt] (1.300,-5.140) rectangle ++(1.3,0.52);
\node[font=\scriptsize] at (1.950,-4.880) {8.7$\times$};
\filldraw[fill=win!45!white,draw=white,line width=1pt] (2.600,-5.140) rectangle ++(1.3,0.52);
\node[font=\scriptsize] at (3.250,-4.880) {6.4$\times$};
\filldraw[fill=win!32!white,draw=white,line width=1pt] (3.900,-5.140) rectangle ++(1.3,0.52);
\node[font=\scriptsize] at (4.550,-4.880) {1.24$\times$};
\node[anchor=east,font=\footnotesize] at (-0.100,-5.400) {Rademacher};
\filldraw[fill=win!45!white,draw=white,line width=1pt] (0.000,-5.660) rectangle ++(1.3,0.52);
\node[font=\scriptsize] at (0.650,-5.400) {6.8$\times$};
\filldraw[fill=win!47!white,draw=white,line width=1pt] (1.300,-5.660) rectangle ++(1.3,0.52);
\node[font=\scriptsize] at (1.950,-5.400) {8.2$\times$};
\filldraw[fill=win!48!white,draw=white,line width=1pt] (2.600,-5.660) rectangle ++(1.3,0.52);
\node[font=\scriptsize] at (3.250,-5.400) {10$\times$};
\filldraw[fill=win!43!white,draw=white,line width=1pt] (3.900,-5.660) rectangle ++(1.3,0.52);
\node[font=\scriptsize] at (4.550,-5.400) {5.0$\times$};
\node[anchor=east,font=\footnotesize] at (-0.100,-5.920) {Dense dominant};
\filldraw[fill=win!64!white,draw=white,line width=1pt] (0.000,-6.180) rectangle ++(1.3,0.52);
\node[font=\scriptsize] at (0.650,-5.920) {68$\times$};
\filldraw[fill=win!85!white,draw=white,line width=1pt] (1.300,-6.180) rectangle ++(1.3,0.52);
\node[font=\scriptsize] at (1.950,-5.920) {3{,}400$\times$};
\filldraw[fill=win!74!white,draw=white,line width=1pt] (2.600,-6.180) rectangle ++(1.3,0.52);
\node[font=\scriptsize] at (3.250,-5.920) {252$\times$};
\filldraw[fill=win!73!white,draw=white,line width=1pt] (3.900,-6.180) rectangle ++(1.3,0.52);
\node[font=\scriptsize] at (4.550,-5.920) {228$\times$};
\node[anchor=east,font=\footnotesize] at (-0.100,-6.440) {Band dominant};
\filldraw[fill=win!85!white,draw=white,line width=1pt] (0.000,-6.700) rectangle ++(1.3,0.52);
\node[font=\scriptsize] at (0.650,-6.440) {\textbf{exact}};
\filldraw[fill=win!85!white,draw=white,line width=1pt] (1.300,-6.700) rectangle ++(1.3,0.52);
\node[font=\scriptsize] at (1.950,-6.440) {4{,}500$\times$};
\filldraw[fill=win!85!white,draw=white,line width=1pt] (2.600,-6.700) rectangle ++(1.3,0.52);
\node[font=\scriptsize] at (3.250,-6.440) {1{,}400$\times$};
\filldraw[fill=win!85!white,draw=white,line width=1pt] (3.900,-6.700) rectangle ++(1.3,0.52);
\node[font=\scriptsize] at (4.550,-6.440) {1{,}200$\times$};
\node[anchor=east,font=\footnotesize] at (-0.100,-6.960) {Grcar};
\filldraw[fill=win!34!white,draw=white,line width=1pt] (0.000,-7.220) rectangle ++(1.3,0.52);
\node[font=\scriptsize] at (0.650,-6.960) {1.67$\times$};
\filldraw[fill=win!34!white,draw=white,line width=1pt] (1.300,-7.220) rectangle ++(1.3,0.52);
\node[font=\scriptsize] at (1.950,-6.960) {1.62$\times$};
\filldraw[fill=win!34!white,draw=white,line width=1pt] (2.600,-7.220) rectangle ++(1.3,0.52);
\node[font=\scriptsize] at (3.250,-6.960) {1.61$\times$};
\filldraw[fill=win!34!white,draw=white,line width=1pt] (3.900,-7.220) rectangle ++(1.3,0.52);
\node[font=\scriptsize] at (4.550,-6.960) {1.60$\times$};
\node[anchor=east,font=\footnotesize] at (-0.100,-7.480) {Wilkinson};
\filldraw[fill=win!85!white,draw=white,line width=1pt] (0.000,-7.740) rectangle ++(1.3,0.52);
\node[font=\scriptsize] at (0.650,-7.480) {\textbf{LU fails}};
\filldraw[fill=win!85!white,draw=white,line width=1pt] (1.300,-7.740) rectangle ++(1.3,0.52);
\node[font=\scriptsize] at (1.950,-7.480) {\textbf{LU fails}};
\filldraw[fill=win!85!white,draw=white,line width=1pt] (2.600,-7.740) rectangle ++(1.3,0.52);
\node[font=\scriptsize] at (3.250,-7.480) {\textbf{LU fails}};
\filldraw[fill=win!85!white,draw=white,line width=1pt] (3.900,-7.740) rectangle ++(1.3,0.52);
\node[font=\scriptsize] at (4.550,-7.480) {\textbf{LU fails}};
\node[anchor=south,font=\small\bfseries] at (8.300,-4.070) {vs LU, float64};
\node[font=\scriptsize] at (6.350,-4.400) {$n=1025$};
\node[font=\scriptsize] at (7.650,-4.400) {$n=2400$};
\node[font=\scriptsize] at (8.950,-4.400) {$n=4097$};
\node[font=\scriptsize] at (10.250,-4.400) {$n=5777$};
\filldraw[fill=win!47!white,draw=white,line width=1pt] (5.700,-5.140) rectangle ++(1.3,0.52);
\node[font=\scriptsize] at (6.350,-4.880) {8.6$\times$};
\filldraw[fill=win!50!white,draw=white,line width=1pt] (7.000,-5.140) rectangle ++(1.3,0.52);
\node[font=\scriptsize] at (7.650,-4.880) {13$\times$};
\filldraw[fill=win!54!white,draw=white,line width=1pt] (8.300,-5.140) rectangle ++(1.3,0.52);
\node[font=\scriptsize] at (8.950,-4.880) {19$\times$};
\filldraw[fill=win!50!white,draw=white,line width=1pt] (9.600,-5.140) rectangle ++(1.3,0.52);
\node[font=\scriptsize] at (10.250,-4.880) {12$\times$};
\filldraw[fill=win!45!white,draw=white,line width=1pt] (5.700,-5.660) rectangle ++(1.3,0.52);
\node[font=\scriptsize] at (6.350,-5.400) {6.7$\times$};
\filldraw[fill=win!47!white,draw=white,line width=1pt] (7.000,-5.660) rectangle ++(1.3,0.52);
\node[font=\scriptsize] at (7.650,-5.400) {8.4$\times$};
\filldraw[fill=win!47!white,draw=white,line width=1pt] (8.300,-5.660) rectangle ++(1.3,0.52);
\node[font=\scriptsize] at (8.950,-5.400) {8.5$\times$};
\filldraw[fill=win!52!white,draw=white,line width=1pt] (9.600,-5.660) rectangle ++(1.3,0.52);
\node[font=\scriptsize] at (10.250,-5.400) {16$\times$};
\filldraw[fill=win!70!white,draw=white,line width=1pt] (5.700,-6.180) rectangle ++(1.3,0.52);
\node[font=\scriptsize] at (6.350,-5.920) {144$\times$};
\filldraw[fill=win!71!white,draw=white,line width=1pt] (7.000,-6.180) rectangle ++(1.3,0.52);
\node[font=\scriptsize] at (7.650,-5.920) {168$\times$};
\filldraw[fill=win!75!white,draw=white,line width=1pt] (8.300,-6.180) rectangle ++(1.3,0.52);
\node[font=\scriptsize] at (8.950,-5.920) {279$\times$};
\filldraw[fill=win!73!white,draw=white,line width=1pt] (9.600,-6.180) rectangle ++(1.3,0.52);
\node[font=\scriptsize] at (10.250,-5.920) {224$\times$};
\filldraw[fill=win!85!white,draw=white,line width=1pt] (5.700,-6.700) rectangle ++(1.3,0.52);
\node[font=\scriptsize] at (6.350,-6.440) {\textbf{exact}};
\filldraw[fill=win!85!white,draw=white,line width=1pt] (7.000,-6.700) rectangle ++(1.3,0.52);
\node[font=\scriptsize] at (7.650,-6.440) {\textbf{exact}};
\filldraw[fill=win!85!white,draw=white,line width=1pt] (8.300,-6.700) rectangle ++(1.3,0.52);
\node[font=\scriptsize] at (8.950,-6.440) {\textbf{exact}};
\filldraw[fill=win!85!white,draw=white,line width=1pt] (9.600,-6.700) rectangle ++(1.3,0.52);
\node[font=\scriptsize] at (10.250,-6.440) {\textbf{exact}};
\filldraw[fill=win!42!white,draw=white,line width=1pt] (5.700,-7.220) rectangle ++(1.3,0.52);
\node[font=\scriptsize] at (6.350,-6.960) {4.8$\times$};
\filldraw[fill=win!42!white,draw=white,line width=1pt] (7.000,-7.220) rectangle ++(1.3,0.52);
\node[font=\scriptsize] at (7.650,-6.960) {4.5$\times$};
\filldraw[fill=win!43!white,draw=white,line width=1pt] (8.300,-7.220) rectangle ++(1.3,0.52);
\node[font=\scriptsize] at (8.950,-6.960) {4.9$\times$};
\filldraw[fill=win!43!white,draw=white,line width=1pt] (9.600,-7.220) rectangle ++(1.3,0.52);
\node[font=\scriptsize] at (10.250,-6.960) {4.8$\times$};
\filldraw[fill=win!85!white,draw=white,line width=1pt] (5.700,-7.740) rectangle ++(1.3,0.52);
\node[font=\scriptsize] at (6.350,-7.480) {\textbf{LU fails}};
\filldraw[fill=win!85!white,draw=white,line width=1pt] (7.000,-7.740) rectangle ++(1.3,0.52);
\node[font=\scriptsize] at (7.650,-7.480) {\textbf{LU fails}};
\filldraw[fill=win!85!white,draw=white,line width=1pt] (8.300,-7.740) rectangle ++(1.3,0.52);
\node[font=\scriptsize] at (8.950,-7.480) {\textbf{LU fails}};
\filldraw[fill=win!85!white,draw=white,line width=1pt] (9.600,-7.740) rectangle ++(1.3,0.52);
\node[font=\scriptsize] at (10.250,-7.480) {\textbf{LU fails}};
\end{tikzpicture}

\captionof{figure}{Error of Householder QR (top) and LU (bottom) divided by the error of our solver, on the Apple M4 Pro (Section~\ref{sec:accuracy}). Green: more accurate; red: less accurate. ``Exact'': our error is zero.}\label{fig:intro-accuracy}
\end{minipage}\par\medskip

\item \textbf{More accurate in theory.} Under the assumptions of Theorem~\ref{thm:main}, the computed solution has relative forward error at most $4nuK/(1-4nuK)$, where $u$ is the unit roundoff and $K=\norm{A^{-1}}_2\norm A_F$. This bound is fully explicit, with no $O(u^2)$ remainder; to leading order, the error is $2nuK$ (Corollary~\ref{cor:first-order}). Compensation makes the right-hand-side error second order and the back-substitution error $3u$, independently of $n$. By comparison, directly combining the best published bounds for the factorization, the right-hand side, and back substitution gives about $23nuK$ to $35nuK$ for Givens QR, and published bounds for Householder QR in working precision give about $6n^2uK$, both to leading order. See Table~\ref{tab:intro-error} for the comparison of error bounds, and Section~\ref{sec:comparison} for details.
\par\medskip\noindent\begin{minipage}{\linewidth}
\centering\small
\begin{tabular}{@{}lll@{}}\toprule
Error Type & Prior best result & Ours\\\midrule
factorization & $11nu$ & $2nu$\\
right-hand side& $11nu$ & $O(n^2u^2)$\\
back substitution & $nu$ & $3u$\\
forward& $23nuK$ & $2nuK$\\\bottomrule
\end{tabular}
\captionof{table}{Leading-order error bounds for the steps of a QR-based solver for an $n\times n$ system: factorization error (reducing $A$ to triangular form $R$), right-hand-side error (applying the same operations to $b$), and back-substitution error (solving $Rx=\tilde b$); the last row is the resulting forward error. See Section~\ref{sec:comparison} for details.}\label{tab:intro-error}
\end{minipage}\par\medskip

\end{enumerate}
We developed the solver with Codex on the Apple M4 Pro and formalized its error analysis in Lean~\cite{lean} (Figure~\ref{fig:lean}). We also tested a Linux implementation of the solver on an AMD EPYC system: it produces identical errors but is slower than tuned Householder QR on 25 of the 48 problems, so the speed advantage is platform-dependent (Appendix~\ref{app:linux}). This work demonstrates that, with AI assistance, we can jointly optimize a numerical algorithm, its low-level implementation, and its stability proof, to improve its speed and accuracy in both theory and practice.

\begin{figure}[htbp]
\centering
\begingroup
\begin{tikzpicture}
\node[draw=black!30,rounded corners=3pt,fill=white,inner sep=6pt,anchor=north west,text width=5.5cm,align=left] (paper) at (0,0) {%
  {\small\textbf{Theorem~\ref{thm:main}}}\\[4pt]
  \small
  Let $A\in\mathbb R^{n\times n}$, $b\in\mathbb R^n$ with
  entries in $\mathbb F$, $n\ge2$, where
  $A$ is nonsingular and $b\ne0$.
  Assume $u\le1/1024$. If $4nuK<1$, with $K=\norm{A^{-1}}_2\norm A_F$,
  then $\widehat x$ returned by Algorithm~\ref{alg:general} satisfies\par\smallskip
  {\centering$\dfrac{\norm{\widehat x-A^{-1}b}_2}{\norm{A^{-1}b}_2}\le\dfrac{4nuK}{1-4nuK}$.\par}
};
\node[draw=black!30,rounded corners=3pt,fill=white,inner sep=6pt,anchor=north west,text width=9.75cm,align=left] (lean) at ([xshift=0.25cm]paper.north east) {%
  {\setlength{\fboxsep}{2pt}\colorbox{black!82}{\textcolor{white}{\sffamily\bfseries\small L$\exists\forall$N}}}\ \,{\small\texttt{OriginalBackward.lean}}\\[2pt]
  \scriptsize
\begin{alltt}
\textbf{theorem} general_original_forward_allOrder (D : Input) (k : \(\mathbb{Z}\))
    (\(\pi\) : Equiv.Perm (Fin D.n)) (\(\sigma\) : SkipZero)
    (Ainv : Mat D.n) (hAB : D.A * Ainv = 1) (hBA : Ainv * D.A = 1)
    (hb : D.b \(\neq\) 0) (hcap : D.u \(\le\) 1 / 1024)
    (hsmall : 4 * (D.n : \(\mathbb{R}\)) * D.u * conditionQuantity D Ainv < 1) :
    euclideanNorm (generalSolution D k \(\pi\) \(\sigma\) - Ainv.mulVec D.b) /
      euclideanNorm (Ainv.mulVec D.b) \(\le\)
      (4 * (D.n : \(\mathbb{R}\)) * D.u * conditionQuantity D Ainv) /
        (1 - 4 * (D.n : \(\mathbb{R}\)) * D.u * conditionQuantity D Ainv)
\end{alltt}
};
\end{tikzpicture}
\endgroup
\caption{Theorem~\ref{thm:main} (left; forward-error part, case $u\le1/1024$) next to its Lean statement (right). Lean checks the statement against formal definitions of the arithmetic and of Algorithm~\ref{alg:general}, using only the standard axioms (Section~\ref{sec:formal}).}\label{fig:lean}
\end{figure}

\subsection{Related work}\label{sec:related}
\paragraph{Scaled Givens and compensation.}
Our solver builds on scaled Givens methods, which modify standard Givens rotations by storing row scaling factors separately, avoiding square roots and reducing the arithmetic cost of row updates~\cite{gentleman,hammarling1974}. To improve accuracy, we use compensated arithmetic, which computes the rounding error of an operation alongside its rounded result and uses it to correct later computations, as in the early work of Kahan and Dekker~\cite{kahan1965,dekker}. Closest to our setting, Borges uses compensation to compute the coefficients of individual Givens rotations more accurately~\cite{borges2021,borges}. That work targets the accuracy of each rotation, not the error of the full solve. Our method instead compensates the solve itself: it carries rounding corrections for the diagonal and right-hand side through elimination and back substitution, while keeping the inexpensive scaled-Givens updates for the remaining entries.

\paragraph{Error analysis and refinement.}
Deterministic error analyses of QR-based solvers give bounds whose constants are either unspecified or larger than ours; explicit bounds for the computed solution appear mainly in early work (Section~\ref{sec:comparison}). Under a probabilistic model of rounding errors, Connolly and Higham obtain bounds with a smaller dimension dependence for Householder and Givens QR~\cite{connolly}. Iterative refinement improves a computed solution by solving for corrections from its residuals~\cite{demmel2006,refinement,higham-mary2022}. Compensation instead acts within a single solve, at a cost of $O(n^2)$ additional operations and $O(n)$ additional storage. The two are complementary: refinement could be applied on top of our solver.

\paragraph{AI-assisted development.}
Most AI systems for numerical software optimize speed alone: AlphaTensor, AlphaDev, and AlphaEvolve discover faster algorithms and programs~\cite{alphatensor,alphadev,alphaevolve}, and AlgoTune benchmarks language-model agents on speeding up numerical code~\cite{algotune}. AutoNumerics-Zero targets both speed and accuracy, but measures accuracy only empirically~\cite{autonumerics}. Other work pairs AI with Lean proofs, but none proves an improved accuracy bound: AutoOPT verifies convergence proofs for optimization methods in exact arithmetic~\cite{autoopt2026}, while Aqueduct and Browne et al.\ prove that AI-optimized code is equivalent to its original specification, so accuracy is preserved rather than improved~\cite{aqueduct2026,browne2026}. We instead use AI to jointly optimize the algorithm, its implementation, and its rounding-error analysis, improving speed and accuracy in both theory and practice. This includes a Lean-checked forward error bound for the computed solution, with an explicit leading constant, whereas standard analyses usually leave such constants unspecified~\cite[Thm.~19.4]{higham},~\cite{higgins2025}.

\bigskip
\section{Arithmetic model and compensated operations}\label{sec:design}
\subsection{Floating-point arithmetic and notation}\label{sec:floating-point}
Let $\mathbb F$ denote the binary floating-point system with $p\ge2$ significant bits and unbounded exponents:
\[
\mathbb F=\{0\}\cup\{m2^e:m,e\in\mathbb Z,\ 0<|m|<2^p\}
\]
Let $\RN:\mathbb R\to\mathbb F$ denote rounding to nearest, with ties to even, and let $u=2^{-p}$ be its unit roundoff. Arithmetic expressions denote exact real operations unless rounding is explicitly indicated.

For each $a,b\in\mathbb F$, the standard relative-error model \cite{higham} gives a real number $\delta$ such that
\begin{equation}\label{eq:rounding-model}
\RN(a\circ b)=(a\circ b)(1+\delta),\qquad |\delta|\le u,
\qquad \circ\in\{+,-,\times,/\},
\end{equation}
where division requires $b\ne0$. We additionally assume a fused multiply-add (FMA) operation, which computes $ab+c$ with a single final rounding, without first rounding the product $ab$:
\begin{equation}\label{eq:fma-model}
\FMA(a,b,c)=\RN(ab+c),\qquad a,b,c\in\mathbb F.
\end{equation}
\subsection{Compensated arithmetic and pair representation}\label{sec:pair-representation}
Compensated arithmetic retains rounding-error information in an additional floating-point component and uses it to correct subsequent computations \cite{oro}. To retain rounding-error information, we represent a single value by a pair of floating-point numbers $q=(q_\hi,q_\lo)\in\mathbb F^2$, rather than by one floating-point number. Here, $q_\hi$ refers to the main component and $q_\lo$ refers to the correction component. The value represented by $q$ is defined as
\[
[q]:=q_\hi+q_\lo.
\]
Note that $[q]$ need not belong to $\mathbb F$. When we write $-q$, we mean $(-q_\hi,-q_\lo)$.

\subsection{Arithmetic routines}\label{sec:kernels}
We use error-free routines for sums \cite{dekker} and products \cite{karp-markstein}. For completeness, we give the definitions here. For $a,b\in\mathbb F$, let

\noindent\textbf{$\FS(a,b)$:}
\begin{equation}\label{eq:fastsum-main}
\begin{array}{l}
\text{If }|a|<|b|,\text{ interchange }a\text{ and }b.\\
s\gets\RN(a+b),\\
e\gets\RN\bigl(b-\RN(s-a)\bigr),\\
\text{return }(s,e).
\end{array}
\end{equation}

\noindent\textbf{$\operatorname{TwoProduct}(a,b)$:}
\begin{equation}\label{eq:product-main}
\begin{array}{l}
h\gets\RN(ab),\\
t\gets\FMA(a,b,-h),\\
\text{return }(h,t).
\end{array}
\end{equation}
Under the arithmetic model stated in Sections~\ref{sec:floating-point} and~\ref{sec:pair-representation}, they satisfy
\[
\bigl[\FS(a,b)\bigr]=a+b,
\qquad
\bigl[\operatorname{TwoProduct}(a,b)\bigr]=ab.
\]
Following the residual-correction approach in \cite{boldo2023}, we define a routine called \emph{corrected quotient} ($\CQ$). For $z=(z_\hi,z_\lo)\in\mathbb F^2$ and $d=(d_\hi,d_\lo)\in\mathbb F^2$, with $d_\hi\ne0$, let

\noindent\textbf{$\CQ(z,d)$:}
\begin{equation}\label{eq:cq-main}
\begin{array}{l}
q_0\gets\RN(z_\hi/d_\hi),\\
r\gets\FMA(-q_0,d_\hi,z_\hi),\\
t\gets\FMA(-q_0,d_\lo,z_\lo),\\
\text{return }\RN\!\left(q_0+\RN\!\left(\dfrac{\RN(r+t)}{d_\hi}\right)\right).
\end{array}
\end{equation}
$\CQ(z,d)$ is intended to approximate $[z]/[d]$.

We define another routine called \emph{compensated multiply-add} ($\CMA$). For $\alpha\in\mathbb F$ and pairs $v,w\in\mathbb F^2$, let

\noindent\textbf{$\CMA(\alpha,w,v)$:}
\begin{equation}\label{eq:cma-main}
\begin{array}{l}
(h,t)\gets\operatorname{TwoProduct}(\alpha,w_\hi),\\
(s,e)\gets\FS(v_\hi,h),\\
\tau\gets\FMA(\alpha,w_\lo,v_\lo),\\
\text{return }\bigl(s,\RN(\RN(t+e)+\tau)\bigr).
\end{array}
\end{equation}
$\CMA(\alpha,w,v)$ is intended to approximate $[v]+\alpha[w]$.

For $q=(q_\hi,q_\lo)\in\mathbb F^2$, define its normalization by
\[
\mathcal N(q):=\FS(q_\hi,q_\lo).
\]
Note that by our definition, $[\mathcal N(q)]=[q]$, and the main component of $\mathcal N(q)$ is $\RN([q])$.

\bigskip
\section{Main algorithm}\label{sec:algorithm}
We consider the linear system $Ax=b$, where $A\in\mathbb R^{n\times n}$ is nonsingular, $b\in\mathbb R^n\setminus\{0\}$, and all entries of $A$ and $b$ are floating-point numbers. Errors from rounding real-valued input data are excluded from the analysis.

The solver follows classical scaled-Givens elimination \cite{gentleman}, with additional rounding-error compensation in the diagonal and right-hand side. Algorithm~\ref{alg:general} gives the complete method. We describe its steps below.

\subsection{Compensated representation of the diagonal and right-hand side}
As in the classical scaled-Givens algorithm \cite{gentleman}, we apply a sequence of scaled Givens rotations to transform the system to upper triangular form, then solve it by back substitution. What differs from classical scaled-Givens is that we represent the diagonal and right-hand-side entries by compensated pairs.

At a given stage of the algorithm, we use $V\in\mathbb R^{n\times n}$, with entries in $\mathbb F$, to denote the stored matrix. For each $1\le i\le n$, let $\ell_i\in\mathbb F$ denote the correction to $V_{ii}$, so that the pair $d_i:=(V_{ii},\ell_i)$ represents the corrected diagonal entry. Let $c_i=(c_{i,\hi},c_{i,\lo})\in\mathbb F^2$ denote the pair representing the corresponding right-hand-side entry. Write $\ell=(\ell_1,\ldots,\ell_n)^T$ and define
\begin{equation}\label{eq:represented-state}
\widetilde V:=V+\operatorname{diag}(\ell),\qquad
\widetilde c:=([c_1],\ldots,[c_n])^T.
\end{equation}
As in scaled-Givens elimination, we store positive row weights $w_i\in\mathbb F$ separately and write
\[
D_w:=\operatorname{diag}(w_1^{-1/2},\ldots,w_n^{-1/2}).
\]
At that stage, the linear system is represented by $D_w\widetilde Vx=D_w\widetilde c$. The square roots describe this representation and are not evaluated by the solver. Off-diagonal entries and row weights are stored as single floating-point numbers.

Initialize
\begin{equation}\label{eq:initial-state}
V= A,\qquad \ell_i=0,\qquad w_i=1,\qquad c_i=(b_i,0),\qquad 1\le i\le n.
\end{equation}
Elimination proceeds column by column, with $j=1,\ldots,n-1$ and $i=j+1,\ldots,n$.

\subsection{Compensated rotation: retaining diagonal and right-hand-side rounding errors}\label{sec:elimination}
For rows $j<i$, write $a=V_{jj}$, $d=(a,\ell_j)$, $z=V_{ij}$, $f=w_j$, and $g=w_i$ for their values at the start of the step. If $z=0$, leave the state unchanged. We describe the case $a\ne0$ and $|a|\ge|z|$, for which we call the \emph{ordinary} branch. Otherwise, the algorithm proceeds with the \emph{exchanged} branch detailed in Algorithm~\ref{alg:general}. The main difference between the ordinary branch and exchanged branch is that the latter swaps the roles of $a$ and $z$. In a tuple assignment, all right-hand-side expressions are evaluated before any left-hand-side quantity is overwritten. Compute:
\begin{equation}\label{eq:gate-main}
\begin{aligned}
\beta&\gets\CQ((z,0),d),\\
\alpha&\gets\RN(\RN(f/g)\beta),\\
(V_{jj},\ell_j)&\gets\mathcal N\bigl(\CMA(\alpha,(z,0),d)\bigr).
\end{aligned}
\end{equation}
Set $V_{ij}\gets0$ and $h\gets\FMA(\alpha,\beta,1)$, then update the weights as
\[
(w_j,w_i)\gets
(\RN(fh),\RN(gh)).
\]
For each column $m>j$ with $m\ne i$, we update
\begin{equation}\label{eq:trailing-main}
(V_{jm},V_{im})\gets
(\FMA(\alpha,V_{im},V_{jm}),\FMA(-\beta,V_{jm},V_{im})).
\end{equation}

The column $m=i$ requires the old diagonal correction. Write $v=(V_{ji},0)$ and $q=(V_{ii},\ell_i)$, and compute
\begin{equation}\label{eq:diagonal-main}
(s,t)\gets
(\mathcal N\bigl(\CMA(\alpha,q,v)\bigr),\mathcal N\bigl(\CMA(-\beta,v,q)\bigr)).
\end{equation}
Here $s,t\in\mathbb F^2$ are pairs. Store $V_{ji}\gets s_\hi$ and $(V_{ii},\ell_i)\gets t$: the off-diagonal output discards its correction component after normalization, while the new diagonal retains both components.

Apply the same transformation to the right-hand side, without normalizing the resulting pairs:
\begin{equation}\label{eq:rhs-main}
(c_j,c_i)\gets
(\CMA(\alpha,c_i,c_j),\CMA(-\beta,c_j,c_i)).
\end{equation}

\subsection{Compensated back substitution with error independent of \texorpdfstring{$n$}{n}}
After reducing the system to upper triangular form, normalize $c_i\gets\mathcal N(c_i)$ for all $i$. For $j=n,n-1,\ldots,1$, compute
\begin{equation}\label{eq:solve-main}
y_j\gets\CQ(c_j,d_j),\qquad
c_i\gets\mathcal N\bigl(\CMA(-y_j,(V_{ij},0),c_i)\bigr)\quad (i=1,\ldots,j-1),
\end{equation}
and return $\widehat x=y$, where $y=(y_1,\ldots,y_n)^T$. Note that each $y_j$ is a single floating-point number.

Additionally, note that the calls to CQ are well defined because, under suitable assumptions, the main components of $d_j$'s are nonzero (we will show this in Section~\ref{sec:theory}).

\subsection{Complete algorithm and implementation variants}\label{sec:complete-algorithm}
\begin{algorithm}[H]
\footnotesize
\caption{Compensated scaled-Givens solve (general core)}\label{alg:general}
\begin{algorithmic}[1]
\Require Nonsingular $A\in\mathbb R^{n\times n}$ and $b\in\mathbb R^n\setminus\{0\}$, with entries in $\mathbb F$.
\Ensure Computed solution $\widehat x$; under Theorem~\ref{thm:main}, all solve divisors are nonzero.
\State $V\gets A$; $\ell_i\gets0$, $w_i\gets1$, $c_i\gets(b_i,0)$ for $1\le i\le n$.
\For{$j=1,\ldots,n-1$}
  \For{$i=j+1,\ldots,n$}
    \If{$V_{ij}\ne0$}
      \State $(a,\lambda,z,f,g)\gets(V_{jj},\ell_j,V_{ij},w_j,w_i)$.
      \If{$a\ne0$ and $|a|\ge|z|$}
        \State $\mathit{swap}\gets\mathrm{false}$; $\beta\gets\CQ((z,0),(a,\lambda))$; $\alpha\gets\RN(\RN(f/g)\beta)$.
        \State $d\gets\mathcal N(\CMA(\alpha,(z,0),(a,\lambda)))$.
      \Else
        \State $\mathit{swap}\gets\mathrm{true}$; $\beta\gets\CQ((a,\lambda),(z,0))$; $\alpha\gets\RN(\RN(g/f)\beta)$.
        \State $d\gets\mathcal N(\CMA(\alpha,(a,\lambda),(z,0)))$.
      \EndIf
      \State $h\gets\FMA(\alpha,\beta,1)$; $(f',g')\gets(\RN(fh),\RN(gh))$.
      \If{$\mathit{swap}$}
        \State $(f',g')\gets(g',f')$.
      \EndIf
      \State $(V_{jj},\ell_j)\gets d$; $V_{ij}\gets0$.
      \For{$m=j+1,\ldots,n$}
        \If{$m=i$}
          \State $v\gets(V_{ji},0)$; $q\gets(V_{ii},\ell_i)$.
          \If{$\mathit{swap}$}
            \State $(s,t)\gets(\CMA(\alpha,v,q),\CMA(\beta,q,-v))$.
          \Else
            \State $(s,t)\gets(\CMA(\alpha,q,v),\CMA(-\beta,v,q))$.
          \EndIf
          \State $s\gets\mathcal N(s)$; $t\gets\mathcal N(t)$.
          \State $V_{ji}\gets s_\hi$; $(V_{ii},\ell_i)\gets t$.
        \Else
          \If{$\mathit{swap}$}
            \State $(V_{jm},V_{im})\gets(\FMA(\alpha,V_{jm},V_{im}),\FMA(\beta,V_{im},-V_{jm}))$.
          \Else
            \State $(V_{jm},V_{im})\gets(\FMA(\alpha,V_{im},V_{jm}),\FMA(-\beta,V_{jm},V_{im}))$.
          \EndIf
        \EndIf
      \EndFor
      \If{$\mathit{swap}$}
        \State $(c_j,c_i)\gets(\CMA(\alpha,c_j,c_i),\CMA(\beta,c_i,-c_j))$.
      \Else
        \State $(c_j,c_i)\gets(\CMA(\alpha,c_i,c_j),\CMA(-\beta,c_j,c_i))$.
      \EndIf
      \State $(w_j,w_i)\gets(f',g')$.\label{line:rotation-end}
    \EndIf
  \EndFor
\EndFor
\State $c_i\gets\mathcal N(c_i)$ for $1\le i\le n$.\label{line:back-normalize}
\For{$j=n,\ldots,1$}\label{line:back-loop}
  \State $y_j\gets\CQ(c_j,(V_{jj},\ell_j))$.\label{line:back-quotient}
  \For{$i=1,\ldots,j-1$}
    \State $c_i\gets\mathcal N\bigl(\CMA(-y_j,(V_{ij},0),c_i)\bigr)$.\label{line:back-update}
  \EndFor
\EndFor
\State \Return $\widehat x=y$.
\end{algorithmic}
\end{algorithm}

\begin{remark}[Blocked implementation]\label{rem:blocked}
Our implementation applies the rotations of Algorithm~\ref{alg:general} in blocks: it computes the rotations for a block of 16 columns of $A$, then applies them together to the remaining columns, one block at a time. This reorders only rotations that act on disjoint pairs of rows, and such rotations commute exactly in floating-point arithmetic. The implementation therefore returns the same solution as Algorithm~\ref{alg:general}, so the error bounds of Section~\ref{sec:error-analysis} still apply. In Lean we prove that grouping the rotations into panels and tasks, in their original order, does not change the computed solution, and that rotations on disjoint pairs of rows commute exactly (Appendix~\ref{app:lean}). That the implementation's order of rotations returns the same solution is checked on all 56 test problems, whose solutions and factors are bit-identical to those of a direct, unblocked implementation.
\end{remark}

\begin{remark}[Optional preprocessing and row rescaling]\label{rem:solver-options}
Before applying Algorithm~\ref{alg:general}, one may permute the columns
of $A$ and multiply both $A$ and $b$ by $2^k$, where $k\in\mathbb Z$.
We then undo the column permutation in the solution returned by Algorithm~\ref{alg:general}.
During elimination, one may also multiply a stored row, including its
correction components and both corresponding RHS components, by $2^s$,
and its weight by $2^{2s}$, where $s\in\mathbb Z$. The same error bounds apply to these optional operations.
Our implementation sorts the columns by increasing norm, computed approximately, unless $A$ is upper triangular or, for $n\ge32$, has lower bandwidth at most $n/4$. Among the test matrices of Section~\ref{sec:results}, this applies to the Gaussian, Rademacher, dense dominant, and Wilkinson families.
Section~\ref{sec:complete-preparation} justifies the input preprocessing,
while power-of-two row rescaling, with the corresponding weight scaling,
does not change the error analysis in Section~\ref{sec:theory}.
\end{remark}

\begin{remark}[Structured inputs]\label{rem:structured}
Our implementation uses a specialized solver when $A$ is upper Hessenberg and
each column is constant on and above the diagonal. This includes the Frank
matrix~\cite{frank1958}. Subtracting consecutive rows reduces such a matrix to lower bidiagonal form, a
classical factorization~\cite[eq.~(8.1)]{bidiagonal}; the specialized solver then
solves the bidiagonal system with the compensated routines $\FS$, $\CMA$, and $\CQ$ of
Section~\ref{sec:kernels}, in $O(n)$ operations.
Using a specialized solver for certain matrix structures is not unusual;
MATLAB's backslash, for example, follows the same approach~\cite{matlab-mldivide}.
We report results for the Frank matrix separately, in Appendix~\ref{app:frank}.
\end{remark}

\bigskip
\section{Theoretical cost and error analysis}\label{sec:theory}
We now analyze the arithmetic cost and rounding error of Algorithm~\ref{alg:general} under the arithmetic model of Section~\ref{sec:design}.

\subsection{Arithmetic cost}\label{sec:theoretical-cost}

We count one operation for each floating-point addition, subtraction, multiplication, division, or FMA. This differs from the usual flop convention~\cite{golub-vanloan}, which counts an FMA as two operations. Because modern processors execute an FMA as a single instruction, counting an FMA as one operation has been used in several works~\cite{voronenko2007,ameli2025}.

Each rotation that updates $r$ columns costs $2r+58$ operations (Appendix~\ref{app:cost}). In the dense case there are $r$ such rotations for each $r=1,\ldots,n-1$, so elimination costs $\frac23n^3+28n^2+O(n)$ operations. Back substitution adds $O(n^2)$ operations, so solving $Ax=b$ costs $\frac23n^3+O(n^2)$ operations, and compensation contributes only to the $O(n^2)$ term. Exploiting zeros, as in banded matrices, can reduce this count. Table~\ref{tab:qr-arithmetic} compares the leading cost with other QR-based solvers~\cite{higham,gentleman,hammarling1974}. Our solver has the same leading cost as scaled Givens and Householder QR, and two thirds of the cost of normalized Givens rotations.

\subsection{Error analysis}\label{sec:error-analysis}
\subsubsection{Existing error bounds and our contribution}\label{sec:comparison}
We first fix notation. We use $\norm{\cdot}_2$ for the Euclidean vector norm or its induced matrix norm, and $\norm{\cdot}_F$ for the Frobenius norm. Let $x=A^{-1}b$, let $\widehat x$ be the computed solution, and let
\[
 E:=\frac{\norm{\widehat x-x}_2}{\norm x_2},\qquad K:=\norm{A^{-1}}_2\norm A_F
\]
denote the relative forward error and the condition number. A backward error bound states that
\begin{equation}\label{eq:backward-generic}
 (A+\Delta A)\widehat x=b+\Delta b,\qquad \norm{\Delta A}_F\le\eta_A\norm A_F,\qquad \norm{\Delta b}_2\le\eta_b\norm b_2,
\end{equation}
and if $\eta_AK<1$, a standard perturbation argument~\cite[Chap.~7]{higham} gives
\begin{equation}\label{eq:perturbation}
 E\le\frac{(\eta_A+\eta_b)K}{1-\eta_AK}.
\end{equation}
To first order, $E\lesssim c\,uK$ with $c=(\eta_A+\eta_b)/u$. We compare bounds by this coefficient.

Bounds on $E$ with explicit constants appear mainly in early analyses of QR-based solvers. For Householder QR in extended precision, $\eta_A\le13.5nu$ and $\eta_b\le12.5nu$, so that $E\le26nuK/(1-13.5nuK)$~\cite[(9), (21), (22)]{golub-wilkinson1966}. In working precision, $\eta_A\le(3n^2+41n)u$ and $\eta_b\le(3n^2+40n)u$ to first order~\cite{lawson-hanson}, so $c\approx6n^2$. For Givens QR, standard analyses give $\eta_A,\eta_b=O(nu)$ with unspecified constants~\cite[\S19.7]{higham}, and we know of no explicit value of $c$.

A QR-based solver typically has three steps: 1) it reduces $A$ to an upper triangular matrix $\widehat R$ by orthogonal transformations, 2) applies the same transformations to $b$, which gives $\widehat c$, and 3) solves $\widehat R\widehat x=\widehat c$ by back substitution~\cite[Chap.~19]{higham}. The error analysis also bounds the backward error of each step separately. One shows that the computed $\widehat R$, $\widehat c$, and $\widehat x$ are the exact results of steps 1), 2), and 3) for perturbed data,
\begin{equation}\label{eq:steps}
 A+\Delta A_1=Q\widehat R,\qquad b+\Delta b=Q\widehat c,\qquad (\widehat R+F)\widehat x=\widehat c,
\end{equation}
with bounds $\norm{\Delta A_1}_F\le\mu\norm A_F$, $\norm{\Delta b}_2\le\eta_b\norm b_2$, and $\norm F_F\le\tau\norm{\widehat R}_F$. Here $Q$ must be exactly orthogonal. The analysis then combines these bounds: multiplying the last equation by $Q$ gives~\eqref{eq:backward-generic} with $\Delta A=\Delta A_1+QF$ and $\eta_A=\mu+\tau(1+\mu)$. Perturbation theory then bounds the final forward error $E$ by~\eqref{eq:perturbation}. Since orthogonal transformations do not amplify earlier errors, $\mu$ and $\eta_b$ are at most the sum of the errors of the individual transformations. This route has become standard, but making every constant explicit requires extensive bookkeeping, so later work has focused on refining individual terms.

In particular, \cite{gentleman1975,barlow-ipsen1987} reduce $\mu$ and $\eta_b$ for Givens QR from $O(n^2u)$ to $O(nu)$, by grouping the rotations into $2n-3$ stages, each costing $5.5u$ to $8.5u$~\cite{barlow-ipsen1987,gentleman1975,higham}; for Householder QR, \cite{lawson-hanson} gives $\mu\le(3n^2+40n)u+O(u^2)$ and \cite{chang2012} gives $\mu\le(12n^2+126n)u$; and \cite{jeannerod-rump2013,rump-jeannerod2014} sharpen $\tau$ from $nu/(1-nu)$ to $nu$. More recently, \cite{connolly} showed that, under a probabilistic model of rounding errors, $\mu$ is $O(nu)$ for Householder QR and $O(\sqrt n\,u)$ for Givens QR with high probability. Table~\ref{tab:error-sources} collects the deterministic first-order coefficients. To our knowledge, these refinements have not been combined into an explicit constant for $E$.

Our contributions are twofold. The first is the algorithm. We use compensation to retain rounding errors as correction terms. This reduces $\eta_b$ from $O(nu)$ to $O(n^2u^2)$, and $\tau$ from $O(nu)$ to $O(u)$. The second is the error analysis: with AI assistance, we tracked every rounding error through every step and obtained explicit bounds for $\mu$, $\eta_b$, $\tau$, and $E$, with the proof formally verified (Section~\ref{sec:formal}). Each of our constants is smaller than the best published deterministic constant for the same term (Table~\ref{tab:error-sources}). The resulting bound $E\le4nuK/(1-4nuK)$ of Theorem~\ref{thm:main} is fully explicit, with no $O(u^2)$ remainder. Its first-order coefficient is $c=2n+\frac37$, that is, $2n$ to leading order, whereas directly combining the best published step bounds gives $23n$ to $35n$ for Givens QR, and~\cite{lawson-hanson} gives about $6n^2$ for Householder QR in working precision.

\begin{table}[htbp]
\centering\small
\begin{tabular}{@{}llll@{}}\toprule
Term & Givens, scaled Givens & Householder & Ours\\\midrule
$\mu$ (factorization) & $11nu$ to $17nu^*$ & $(3n^2+40n)u$~\cite{lawson-hanson} & {\boldmath$(2n-\frac{18}{7})u$}\\
$\eta_b$ (right-hand side) & $11nu$ to $17nu^*$ & $(3n^2+40n)u$~\cite{lawson-hanson} & {\boldmath$O(n^2u^2)$}\\
$\tau$ (back substitution) & $nu$~\cite{rump-jeannerod2014} & $nu$~\cite{rump-jeannerod2014} & {\boldmath$3u$}\\
$cu$ (forward error) & $23nu$ to $35nu^*$ & $(6n^2+81n)u$ & {\boldmath$(2n+\frac37)u$}\\\bottomrule
\end{tabular}
\caption{First-order bounds for $n\times n$ systems; the last row gives $E\lesssim c\,uK$. Householder entries are taken from bounds derived in working precision. Entries marked $^*$ multiply the per-stage constants $5.5u$ to $8.5u$ by $2n-3$, the usual number of stages for an $n\times n$ matrix~\cite{gentleman1975,barlow-ipsen1987}; they are not stated in the sources. Our bound~\eqref{eq:main} states $4nu$ rather than $(2n+\frac37)u$ because it absorbs the higher-order terms into the constant, leaving no $O(u^2)$ remainder.}\label{tab:error-sources}
\end{table}

\subsubsection{Main result and proof sketch}

\begin{theorem}[Error bounds for the compensated scaled-Givens solver; verified in Lean, Figure~\ref{fig:lean}]\label{thm:main}
Let $n\ge2$, let $A\in\mathbb R^{n\times n}$ be nonsingular, and let $b\in\mathbb R^n\setminus\{0\}$, with entries in $\mathbb F$. Set $x=A^{-1}b$ and $K:=\norm{A^{-1}}_2\norm A_F$. Assume the arithmetic model of Section~\ref{sec:design}, with $p\ge2$ and $u=2^{-p}$. Assume either $n\ge32$ or $u\le1/1024$. Consider Algorithm~\ref{alg:general}, optionally with the exact scaling, column permutation, and row rescaling of Remark~\ref{rem:solver-options}. If $4nuK<1$, the algorithm returns $\widehat x$ satisfying
\[
(A+\Delta A)\widehat x=b+\Delta b,\qquad
\norm{\Delta A}_F\le\eta_A\norm A_F,\qquad
\norm{\Delta b}_2\le\eta_b\norm b_2
\]
for some perturbations $\Delta A$ and $\Delta b$, where
\[
\eta_A=\frac{a u}{1-d u},\qquad
 \eta_b=\frac{2ndu^2}{1-d u},\qquad
 a=2n+\frac37,\quad d=\frac{76n-93}{7}.
\]
The hypotheses imply $1-du>0$. Moreover,
\begin{equation}\label{eq:main}
E:=\frac{\norm{\widehat x-x}_2}{\norm x_2}\le\frac{4nuK}{1-4nuK}.
\end{equation}
\end{theorem}

\begin{corollary}[First-order forward error; verified in Lean]\label{cor:first-order}
Under the assumptions of Theorem~\ref{thm:main}, if also $32nuK\le1$, then
\[
E\le\bigl(2n+\tfrac37\bigr)uK+100\,n^2u^2K^2.
\]
Thus, to leading order, the forward error is $2nuK$; the remaining terms are smaller by a factor of order $1/n$ or $nuK$.
\end{corollary}

\paragraph{Proof sketch.}
The full proof is given in Appendix~\ref{app:complete-proof}; we outline its five steps here.

\emph{One rotation.} Consider the rotation that eliminates $V_{ij}$ using rows $j$ and $i$, with $j<i$. For a column $k\ge j$, let
\[
 v=\begin{pmatrix}\widetilde V_{jk}/\sqrt{w_j}\\ \widetilde V_{ik}/\sqrt{w_i}\end{pmatrix}
\]
hold the actual entries of rows $j$ and $i$ in column $k$, where $\widetilde V=V+\operatorname{diag}(\ell)$ includes the diagonal corrections, and let $\widehat v$ be the computed result. Lemma~\ref{lem:cp-local} shows that
\[
 \widehat v=Gv+\delta,\qquad \norm{\delta}_2\le\rho uq\norm{v}_2,\qquad \norm{G}_2,\norm{G^{-1}}_2\le\rho=(1-u)^{-2},
\]
where $G$ is the exact $2\times2$ map defined by the computed rotation coefficients and
\[
 q=\begin{cases}1,&k\ne i,j,\\ 1+14u,&k=j,\\ 1+8u,&k=i.\end{cases}
\]

\emph{All rotations.} By Lemma~\ref{lem:cp-layers}, the rotations can be grouped into $L=2n-3$ layers, each acting on disjoint pairs of rows. Each layer therefore satisfies the same error bound as a single rotation, and these bounds add up across the layers. Let $R$ be the triangular matrix at the end of elimination, including its diagonal corrections, let $S=\operatorname{diag}(w_i^{-1/2})$ contain the final row weights, and let $G_t$ combine the maps $G$ of the rotations in layer $t$. Then
\[
 (G_L\cdots G_1)^{-1}SR=A+\Delta A_1,\qquad \norm{\Delta A_1}_F\le\mu\norm A_F,\qquad \mu=\bigl(2n-\tfrac{18}{7}\bigr)u+O(n^2u^2).
\]

\emph{Right-hand side.} The right-hand side is rotated together with $A$ by the same maps $G_t$. Throughout elimination, each of its entries is stored as a pair $(c_{i,\hi},c_{i,\lo})$ that retains its rounding correction, whereas for $A$ only the diagonal is. Let $c$ be the right-hand side at the end of elimination. Then
\[
 (G_L\cdots G_1)^{-1}Sc=b+\Delta b,\qquad \norm{\Delta b}_2\le\eta_b\norm b_2,\qquad \eta_b=O(n^2u^2),
\]
so this error is second order (Lemma~\ref{lem:cp-rhs-local}).

\emph{Back substitution.} The computed solution satisfies
\[
 (R+F)\widehat x=c,\qquad |F|\le\gamma_3|R|,\qquad \gamma_3=\frac{3u}{1-3u}.
\]
For ordinary back substitution, the corresponding bound grows with $n$~\cite[Chap.~8]{higham}. Here it does not. Each numerator $c_i-\sum_{j>i}R_{ij}\widehat x_j$ is accumulated with $\CMA$ at a cost of one rounding, and the division by $R_{ii}$ with $\CQ$ adds two more. Combining this with the elimination step gives
\[
 (A+\Delta A)\widehat x=b+\Delta b,\qquad \Delta A=\Delta A_1+(G_L\cdots G_1)^{-1}SF,\qquad \norm{\Delta A}_F\le\eta_A\norm A_F,
\]
with $\eta_A=(2n+\frac37)u+O(n^2u^2)$.

\emph{Forward error.} A standard perturbation argument~\cite[Chap.~7]{higham} gives
\[
 E\le\frac{(\eta_A+\eta_b)K}{1-\eta_AK}.
\]
Under the hypothesis $4nuK<1$, Lemma~\ref{lem:cp-envelopes} gives $\eta_AK+(1-4nuK)\eta_bK\le4nuK$, which is equivalent to $(\eta_A+\eta_b)K/(1-\eta_AK)\le4nuK/(1-4nuK)$ and yields \eqref{eq:main}. Thus all second-order terms are absorbed into the constant $4n$.

\subsubsection{Formal verification in Lean}\label{sec:formal}
We formalize the compensated scaled-Givens solver and the preceding error analysis in Lean~4 using mathlib \cite{lean,mathlib}. The formalization specifies the arithmetic model of Section~\ref{sec:design}, defines the algorithm of Section~\ref{sec:algorithm}, and establishes Theorem~\ref{thm:main}. Figure~\ref{fig:lean} in the introduction shows the main Lean theorem next to Theorem~\ref{thm:main}. Formalization of the underlying software and hardware implementations is outside this work. Further details are given in Appendix~\ref{app:lean}.

\bigskip
\section{Numerical experiments}\label{sec:results}
We test whether the advantages predicted by Section~\ref{sec:theory} carry over to practice. We implemented the solver in C++ for float32 and float64 and developed it on an Apple M4 Pro, which is the platform reported in this section. An independent reimplementation on an AMD EPYC 9354 Linux system is reported in Appendix~\ref{app:linux}. We compare our solver with LAPACK~\cite{lapack} Householder QR and LU with partial pivoting. Full details are given in Appendix~\ref{app:experiments}.

\subsection{Test problems}\label{sec:protocol}
Table~\ref{tab:test-matrices} lists the six matrix families, each with $n\in\{1025,2400,4097,5777\}$. The Gaussian and Rademacher families are generic dense matrices. The dense dominant and band dominant families give well-conditioned systems, for which the premise of Theorem~\ref{thm:main} holds. Grcar's matrix~\cite{grcar1989} is a classical test matrix. Wilkinson's matrix~\cite{wilkinson1961} is the worst case for LU with partial pivoting. For each test problem, we choose $A$ with entries in $\mathbb F$ and $x_*\in\{-1,1\}^n$ so that every entry of $b=Ax_*$ is exactly representable in $\mathbb F$. This allows the relative forward error $\norm{\widehat x-x_*}_2/\norm{x_*}_2$ to be computed exactly.

\begin{table}[htbp]
\centering\small
\renewcommand{\arraystretch}{1.15}
\begin{tabularx}{\linewidth}{@{}l>{\raggedright\arraybackslash}Xl>{\raggedright\arraybackslash}p{3.3cm}@{}}\toprule
Family & Description & $\kappa_2(A)$ & What it tests\\\midrule
\multicolumn{4}{@{}l}{\textit{Random dense}}\\
Gaussian & Random normal entries, rounded to multiples of $2^{-8}$, plus $2^{-9}$ on the diagonal & $9.31\cdot10^{3}$--$5.30\cdot10^{4}$ & Generic dense input; $4nuK\ge1$ in float32\\\addlinespace[2pt]
Rademacher & Random $\pm1$ entries, plus $1/2$ on the diagonal & $4.07\cdot10^{3}$--$1.91\cdot10^{4}$ & Generic dense input with discrete entries\\\addlinespace[4pt]
\multicolumn{4}{@{}l}{\textit{Random, well conditioned}}\\
Dense dominant & Symmetric, strictly diagonally dominant & $1.03$--$1.06$ & Premise of Theorem~\ref{thm:main} holds\\\addlinespace[2pt]
Band dominant & Symmetric, strictly diagonally dominant, half-bandwidth $\lfloor n/4\rfloor$ & $1.02$--$1.04$ & Banded structure; premise holds\\\addlinespace[4pt]
\multicolumn{4}{@{}l}{\textit{Classical structured}}\\
Grcar & $1$ on the diagonal and first three superdiagonals, $-1$ on the subdiagonal & $3.63$ & Classical test matrix~\cite{grcar1989}\\\addlinespace[2pt]
Wilkinson & $1$ on the diagonal and last column, $-1$ below the diagonal & $461$--$2.60\cdot10^{3}$ & Worst case for LU with partial pivoting~\cite{wilkinson1961}\\\bottomrule
\end{tabularx}
\caption{The 48 test problems. The six families differ in structure (dense, banded, Hessenberg, triangular plus a column), in origin (random or classical), and in conditioning, and each is tested at four sizes in both precisions. The same matrices are used in float32 and float64. The column $\kappa_2(A)$ gives the range of the 2-norm condition number over the four values of $n$, computed from a full singular value decomposition in float64.}\label{tab:test-matrices}
\end{table}

\subsection{Accuracy}\label{sec:accuracy}
We measure accuracy by the relative forward error $\norm{\widehat x-x_*}_2/\norm{x_*}_2$, which is computed exactly (Section~\ref{sec:protocol}). We use the standard LAPACK routines for Householder QR (\texttt{xGEQRF}, \texttt{xORMQR}, \texttt{xTRTRS}) and LU with partial pivoting (\texttt{xGETRF}, \texttt{xGETRS}) as accuracy baselines. Each platform provides its own library implementing these routines. On the Apple M4 Pro, it is Apple Accelerate~\cite{accelerate} in macOS 26.5; on Linux, it is AMD Optimizing CPU Libraries (AOCL) 5.3.2~\cite{aocl}. The baselines are run with default settings. The results are in Table~\ref{tab:accuracy}.

Our solver has smaller errors than QR on 43 of the 48 problems on the Apple M4 Pro. For problems where both errors are nonzero, the geometric mean of the error ratio (ours to QR) is 0.018 (float32) and 0.079 (float64). The problems on which our solver is less accurate than QR are all float32 Gaussian and Rademacher problems, in which case $4nuK>1$. As for the LU baseline, it fails on all Wilkinson problems, returning non-finite values. Where it succeeds, our solver has smaller errors on all 40 problems, with geometric mean error ratios (ours to LU) of 0.040 (float32) and 0.055 (float64). On Wilkinson's matrix, much of our advantage comes from the column order of Remark~\ref{rem:solver-options}. Without it, our errors are between $6\cdot10^{-6}$ and $3\cdot10^{-5}$ (float32) and between $9\cdot10^{-15}$ and $5\cdot10^{-14}$ (float64). With the same column order, LU succeeds and returns the exact solution, and QR is 30 to 210 times more accurate than without it, though still less accurate than our solver. Our errors are bit-identical on an AMD EPYC Linux system. There, against AOCL QR, which is more accurate than Accelerate QR in float32, our solver has smaller errors on 38 of the 48 problems. It is less accurate on the eight float32 Gaussian and Rademacher problems, by at most a factor of 9.6, and on two float64 problems, by at most a factor of 1.4 (Appendix~\ref{app:linux}).

\begin{table}[htbp]
\centering\small
\begin{tabular}{@{}llrrrcc@{}}\toprule
& & \multicolumn{3}{c}{Forward error (geometric mean)} & \multicolumn{2}{c}{Ours smaller (of 4)}\\\cmidrule(lr){3-5}\cmidrule(l){6-7}
Precision & Family & Ours & QR & LU & vs QR & vs LU\\\midrule
float32 & Gaussian & $3.92\cdot10^{-4}$ & {\boldmath$3.77\cdot10^{-4}$} & $1.50\cdot10^{-3}$ & 1 & 4\\
 & Rademacher & {\boldmath$7.20\cdot10^{-5}$} & $9.10\cdot10^{-5}$ & $5.24\cdot10^{-4}$ & 2 & 4\\
 & Dense dominant & {\boldmath$4.11\cdot10^{-8}$} & $1.73\cdot10^{-5}$ & $1.40\cdot10^{-5}$ & 4 & 4\\
 & Band dominant & {\boldmath$7.57\cdot10^{-9}$}$^\dagger$ & $7.93\cdot10^{-6}$ & $5.81\cdot10^{-6}$ & 4 & 4\\
 & Grcar & {\boldmath$7.06\cdot10^{-8}$} & $2.72\cdot10^{-7}$ & $1.15\cdot10^{-7}$ & 4 & 4\\
 & Wilkinson & {\boldmath$4.56\cdot10^{-8}$} & $8.02\cdot10^{-4}$ & fails & 4 & --\\
\addlinespace
float64 & Gaussian & {\boldmath$2.43\cdot10^{-13}$} & $8.41\cdot10^{-13}$ & $3.07\cdot10^{-12}$ & 4 & 4\\
 & Rademacher & {\boldmath$9.22\cdot10^{-14}$} & $2.35\cdot10^{-13}$ & $8.59\cdot10^{-13}$ & 4 & 4\\
 & Dense dominant & {\boldmath$1.81\cdot10^{-17}$} & $3.33\cdot10^{-15}$ & $3.56\cdot10^{-15}$ & 4 & 4\\
 & Band dominant & {\boldmath$0$} & $2.49\cdot10^{-15}$ & $2.30\cdot10^{-15}$ & 4 & 4\\
 & Grcar & {\boldmath$3.84\cdot10^{-17}$} & $6.09\cdot10^{-16}$ & $1.82\cdot10^{-16}$ & 4 & 4\\
 & Wilkinson & {\boldmath$0$} & $1.45\cdot10^{-12}$ & fails & 4 & --\\
\bottomrule\end{tabular}

\caption{Relative forward errors on the Apple M4 Pro of our solver, standard Householder QR, and LU with partial pivoting, both from Accelerate. Each entry is the geometric mean of the nonzero errors over the four values of $n$; $0$ means that all four errors are zero, and $\dagger$ marks a mean that omits a zero error. The smallest error in each row is in bold. ($n$ is the matrix $A$'s dimension.) ``Ours smaller'' gives the number of the four values of $n$ for which our error is strictly smaller. LU fails on all Wilkinson problems, returning non-finite values.}\label{tab:accuracy}\label{tab:apple-accuracy-summary}
\end{table}

\paragraph{Comparison with the error bound.}
Among the 48 test problems, we can rigorously verify the condition $4nuK<1$ for 30 of them using the bounds on $K$ derived in Appendix~\ref{app:experiments}. In these 30 cases, the observed errors are zero in nine cases and otherwise five to nine orders of magnitude smaller than the theoretical bound. For problems where $4nuK\geq 1$, including all float32 Gaussian and Rademacher problems, the bound is no longer informative, although the observed errors remain moderate.

\subsection{Speed}\label{sec:performance}
We report the time to solve $Ax=b$, from preprocessing through back substitution. After a warmup, each solver is timed ten times, and we take the median. We ran the whole experiment twice and report both runs. As the speed baseline, we use the fastest Householder QR configuration measured for each problem. The fastest configurations come from Accelerate and OpenBLAS~\cite{openblas} on the Apple M4 Pro. The results are in Table~\ref{tab:speed}.

Our solver is faster than the fastest QR configuration on 41 of the 48 problems on the Apple M4 Pro, in both the primary and the repeat run. The geometric mean of the time ratio (ours to QR) is 0.706 (float32) and 0.669 (float64), with similar values in the repeat run. Our solver does best relative to QR on the structured Grcar and Wilkinson matrices, and all of its losses are on the dense problems, mostly with $n=5777$. On Wilkinson's matrix, this also depends on the column order: without it, our solver is on average 2.4 (float32) and 2.7 (float64) times slower, and about as fast as QR for $n\ge2400$, with time ratios between 0.93 and 1.12. On an AMD EPYC Linux system, an independent reimplementation is slower than the fastest measured QR configuration on 25 of the 48 problems, with geometric mean time ratios of 1.265 (float32) and 0.918 (float64), although the float64 ratio is sensitive to the load on this shared machine (Appendix~\ref{app:linux}). The speed advantage therefore does not transfer automatically across platforms.

For reference, LU with partial pivoting with default settings is faster than our solver, consistent with its lower operation count (Table~\ref{tab:lu-time}).

\begin{table}[htbp]
\centering\small

\begin{tabular}{@{}llrrcc@{}}\toprule
& & \multicolumn{2}{c}{Time ratio, ours/QR} & \multicolumn{2}{c}{Ours faster (of 4)}\\\cmidrule(lr){3-4}\cmidrule(l){5-6}
Precision & Family & Primary & Repeat & Primary & Repeat\\\midrule
float32 & Gaussian & 0.931 & 0.932 & 3 & 4\\
 & Rademacher & 0.925 & 0.951 & 3 & 3\\
 & Dense dominant & 0.927 & 0.939 & 3 & 3\\
 & Band dominant & 0.803 & 0.821 & 4 & 4\\
 & Grcar & 0.493 & 0.497 & 4 & 4\\
 & Wilkinson & 0.391 & 0.394 & 4 & 4\\
\addlinespace
float64 & Gaussian & 0.936 & 0.957 & 3 & 2\\
 & Rademacher & 0.951 & 0.964 & 2 & 2\\
 & Dense dominant & 0.923 & 0.945 & 3 & 3\\
 & Band dominant & 0.723 & 0.759 & 4 & 4\\
 & Grcar & 0.427 & 0.422 & 4 & 4\\
 & Wilkinson & 0.353 & 0.353 & 4 & 4\\
\bottomrule\end{tabular}

\caption{Time of our solver relative to the fastest measured QR configuration on the Apple M4 Pro. Each entry is the geometric mean of (time of our solver)/(time of fastest QR) over the four values of $n$. ($n$ is the matrix $A$'s dimension.) Ratios below $1$ mean our solver is faster. ``Ours faster'' gives the number of the four values of $n$ for which our solver is faster, in the primary and repeat runs.}\label{tab:speed}\label{tab:apple-timing}
\end{table}

\begin{table}[htbp]
\centering\small
\begin{tabular}{@{}llrr@{}}\toprule
& & \multicolumn{2}{c}{Time ratio, ours/LU}\\\cmidrule(l){3-4}
Platform & Precision & Primary & Repeat\\\midrule
Apple M4 Pro & float32 & 1.783 & 1.804\\
 & float64 & 1.510 & 1.545\\
\addlinespace
Linux & float32 & -- & --\\
 & float64 & 2.343 & 2.025\\
\bottomrule\end{tabular}

\caption{Time of our solver relative to LU with partial pivoting with default settings (Accelerate on the Apple M4 Pro, AOCL on Linux). Each entry is the geometric mean of (time of our solver)/(time of LU) over the problems on which LU succeeds. Ratios above $1$ mean that LU is faster. In float32 on Linux, the time of AOCL's default LU is dominated by threading overhead, so we do not report it (Appendix~\ref{app:linux-lu}).}\label{tab:lu-time}
\end{table}

\section{Conclusions}\label{sec:discussion}
We presented a compensated scaled-Givens QR solver for dense linear systems $Ax=b$. The solver carries rounding corrections for the diagonal and right-hand side through elimination and back substitution, while storing the remaining entries as single floating-point numbers. It requires $\frac23n^3+O(n^2)$ operations, counting each FMA as one operation, which matches the leading cost of Householder QR. Under the assumptions of Theorem~\ref{thm:main}, the computed solution has relative forward error at most $4nuK/(1-4nuK)$, and this bound is formalized in Lean. On the reported benchmarks, our solver is faster than the fastest measured LAPACK Householder QR configuration on 41 of the 48 test problems on an Apple M4 Pro, but slower on 25 of the 48 on an AMD EPYC Linux system, indicating that the speed gains achieved during development are specific to the target platform. Its forward error is smaller than that of LAPACK QR with default settings on 43 and 38 of the 48 problems, respectively, and smaller than that of LU with partial pivoting on all 40 problems in which LU succeeds, on both platforms.

The algorithm, its implementation, and its error analysis were developed together with AI assistance. Because each change to the algorithm alters its rounding-error behavior, the proof had to be revised along with the code, and AI assistance made it practical to iterate on both. It also carried out the bookkeeping needed for a forward error bound with an explicit leading constant. These results suggest that AI-assisted development can improve speed and accuracy together, in both theory and practice, rather than trading one for the other.

Our experiments cover two platforms, an Apple M4 Pro and an AMD EPYC Linux system; broader evaluation should include additional hardware and matrices arising in applications. Theorem~\ref{thm:main} and its Lean formalization assume an arithmetic model without overflow or underflow, and extending them to a finite exponent range is a natural next step. More broadly, the same approach may extend to least-squares problems and to LU-based solvers.

\newpage

\begingroup\raggedright

\endgroup
\clearpage
\appendix
\section{Detailed arithmetic cost}\label{app:cost}
Table~\ref{tab:compensated-elimination-cost} gives the cost of one compensated scaled-Givens rotation that updates $r$ columns, both with each FMA counted once and in conventional flops.

\begin{table}[htbp]
\centering
\small
\begin{tabularx}{\linewidth}{@{}Xrr@{}}
\toprule
\textbf{Operation group}
& \textbf{FMA counted once}
& \textbf{FLOPs} \\
\midrule
Coefficient generation, two weights,
compensated pivot
& 22 & 27 \\

$r-1$ ordinary column pairs
& $2(r-1)$ & $4(r-1)$ \\

One compensated diagonal-column pair
& 22 & 26 \\

Compensated right-hand-side pair
& 16 & 20 \\
\midrule
\textbf{Total per rotation}
& $\boldsymbol{2r+58}$
& $\boldsymbol{4r+69}$ \\
\bottomrule
\end{tabularx}

\caption{Cost of one compensated scaled-Givens rotation updating $r$ columns.}

\label{tab:compensated-elimination-cost}
\end{table}

In the dense case, for each $r=1,\ldots,n-1$, there are $r$ rotations that each update $r$ columns. Summing gives
\begin{align}
C_{\mathrm{elim}}^{\mathrm{ops}}(n)
&=\sum_{r=1}^{n-1}r(2r+58) \notag\\
&=\frac23n^3+28n^2-\frac{86}{3}n,
\label{eq:count-faflop}\\[4pt]
C_{\mathrm{elim}}^{\mathrm{FLOP}}(n)
&=\sum_{r=1}^{n-1}r(4r+69) \notag\\
&=\frac43n^3+\frac{65}{2}n^2-\frac{203}{6}n.
\label{eq:count-flop}
\end{align}
These counts cover elimination only. Back substitution adds $O(n^2)$ operations.

\clearpage
\section{Details of Lean formalization}\label{app:lean}

This appendix explains how our formalization corresponds to
Sections~\ref{sec:design}--\ref{sec:algorithm} and
Theorem~\ref{thm:main}. The formalization also allows an optional orthogonal preprocessing of the rows (a Haar transform), which our implementation does not use; Theorem~\ref{thm:main} is the case without it. The source is the \texttt{proof} directory of \url{https://github.com/xinjiegit/cgsolve}; the declarations below are in the namespace
\texttt{StableQRReconstruction}.

\paragraph{Specifying the arithmetic.}
Floating-point numbers are represented as the real numbers satisfying the
predicate \texttt{BinaryGridWord}, which characterizes membership in
$\mathbb F$. The definition \texttt{binaryRN} in \texttt{BinaryRounding.lean} specifies rounding with ties-to-even. Its exactness on $\mathbb F$ and the standard relative-error bound are proved from this definition. The rounded arithmetic operations, including FMA, are then defined using \texttt{binaryRN}. These definitions formalize the arithmetic model of Section~\ref{sec:floating-point}.

A \texttt{WordPair} stores the high and low components of a compensated
value. \texttt{fastSum}, \texttt{product}, \texttt{deferredCorrect} and \texttt{correctedQuotient} define $\FS$, $\operatorname{TwoProduct}$, $\CMA$ and $\CQ$ from Section~\ref{sec:kernels}, respectively. We also define \texttt{correct} that normalizes the result
of \texttt{deferredCorrect} using $\FS$ for diagonal updates.
Related error-free identities and normalization properties are proved in \texttt{ErrorFreeTransforms.lean}.

\paragraph{Defining the algorithm.}
In  \texttt{ConcreteSolver.lean}, the structure \texttt{SolverState} stores the matrix $V$, diagonal
corrections $\ell$, RHS pairs $c_i$, and row weights $w_i$ of
Section~\ref{sec:algorithm}. The function \texttt{prepare} initializes
this state, including the optional exact common scaling and column
permutation.

The function \texttt{eliminateGate} defines one scaled-Givens step,
including the zero-entry test and the ordinary and exchanged branches of
Algorithm~\ref{alg:general}. 
The definition \texttt{terminalState} applies these steps in column order
after preparation and the optional preprocessing.
Optional power-of-two row rescaling is controlled by two policies that select integer shifts from the updated row weights.
The function \texttt{triangularSolve} first normalizes the terminal RHS
pairs and then performs compensated back substitution.  \texttt{generalSolution} restores the original variable order.

\paragraph{Proving Theorem~\ref{thm:main}.}
The Lean formalization of Theorem~\ref{thm:main} follows the overall proof structure of Section~\ref{sec:error-analysis}: the analysis of elimination and RHS errors, compensated back substitution, and the forward-error bounds.

For elimination, \texttt{LocalDefects.lean} and \texttt{ColumnTransitions.lean} establish the rounding-error bounds and the column bounds for a single rotation. We extend these bounds to the full elimination in \texttt{LayerColumns.lean} and \texttt{MatrixTransport.lean}. The RHS error bounds are established in \texttt{LayerRhsTransport.lean}. For compensated back substitution, \texttt{SubstitutionResidual.lean} proves the residual bound, from which \texttt{SubstitutionPerturbation.lean} constructs a triangular perturbation satisfying \eqref{eq:main-triangular}. \texttt{FullPerturbation.lean} combines the elimination and back-substitution perturbations. \texttt{OriginalBackward.lean}
then proves the backward-error equation of Theorem~\ref{thm:main} for the vector returned by \texttt{generalSolution} and \texttt{ScalarBudgets.lean} and \texttt{RhsEnvelope.lean} establish the bounds \(\eta_A\) and \(\eta_b\) of the theorem, with the parameters $a$ and $d$ of Theorem~\ref{thm:main}. Finally, \texttt{GeneralForward.lean} derives the forward-error estimate and \texttt{ScalarClosure.lean} shows that the estimate satisfies \eqref{eq:main}. The main theorem is \texttt{general\_original\_forward\_allOrder} (Figure~\ref{fig:lean}), whose input structure \texttt{D : Input} contains $n\ge2$, $A$, $b$, and the membership of their entries in $\mathbb F$, and whose arguments \texttt{k}, $\pi$, and $\sigma$ are the exact scaling, the column permutation, and the zero-skipping choice of Algorithm~\ref{alg:general} and Remark~\ref{rem:solver-options}. The case $n\ge32$ is \texttt{general\_original\_forward\_largeOrder}, and the backward-error part of Theorem~\ref{thm:main} is \texttt{actual\_original\_backward\_error\_allOrder}. Corollary~\ref{cor:first-order} is \texttt{general\_original\_forward\_firstOrder} in \texttt{FirstOrder.lean}; the same file also proves the simpler bound $E\le3nuK+100\,n^2u^2K^2$ (\texttt{general\_original\_forward\_firstOrder\_three}).

\paragraph{Blocked evaluation.}
\texttt{OrderedBlocked.lean} defines the blocked evaluation of Remark~\ref{rem:blocked}: the elimination is split into panels of consecutive pivot stages (called banks in the Lean code), whose rotations are applied in tasks of consecutive panels, and back substitution is split into blocks. The panels are evaluated in the original order of the rotations; \texttt{independent\_swap} proves that rotations on disjoint pairs of rows commute. \texttt{orderedBlockedProgram\_eq} proves that, for any panel and task widths, with back-substitution blocks as wide as the panels, the blocked program reaches the same rounded state and returns the same solution as the program of Algorithm~\ref{alg:general}, so the bounds of Theorem~\ref{thm:main} hold for it unchanged. These declarations are in the namespace \texttt{StableQRReconstruction.Blocked}. \texttt{binary32\_blocked\_bound} and \texttt{binary64\_blocked\_bound} state them for the configurations used in Section~\ref{sec:results}: panels of 16 pivot stages, and tasks of four panels in float32 and eight panels in float64.

\paragraph{Verification details and scope.}
Our work was verified with Lean~4 version \texttt{v4.34.0-rc2} and mathlib at commit \texttt{71a80585}. The only axioms used in the formalization are the standard axioms \texttt{propext}, \texttt{Classical.choice}, and \texttt{Quot.sound} (propositional extensionality, the axiom of choice, and the soundness of quotient types). The \texttt{README.md} of the \texttt{proof} directory gives the build and verification instructions.

\clearpage

\section{Experimental protocol and supplementary results}\label{app:experiments}
\small
This appendix gives the details of the Apple M4 Pro experiments of Section~\ref{sec:results}. The source code, the input generator, the measured results, and the scripts that produce every table and figure are available at \url{https://github.com/xinjiegit/cgsolve}.

\subsection{Test problems and conditioning}
\paragraph{Inputs.}
For each family and size, an integer matrix $Z$ and an independently seeded $x_*\in\{-1,1\}^n$ are generated from fixed seeds. We set $A=2^{-s}Z$ and $b=2^{-s}Zx_*$, where the shift $s$ depends only on the family and $n$. The largest absolute row sum of $Z$ is below $2^{24}$, and we check in integer arithmetic that $A$ and $b=Ax_*$ are exactly representable in both precisions, so the float32 and float64 systems have identical entries. Since $x_*$ is known exactly, the squared forward errors are computed exactly as rational numbers from the returned solutions, and all reported error ratios are computed from these exact values.

\paragraph{Conditioning.}
We bound $K=\norm{A^{-1}}_2\norm A_F$ rigorously where possible, in order to decide whether the premise $4nuK<1$ of Theorem~\ref{thm:main} holds. The norm $\norm A_F$ is computed exactly from $Z$, so only $\norm{A^{-1}}_2$ needs to be bounded. Table~\ref{tab:premise} summarizes the outcome.
\begin{itemize}
\item For the dense dominant and band dominant families, $A$ is symmetric and strictly diagonally dominant. By Gershgorin's theorem, its smallest eigenvalue is at least $\min_i(a_{ii}-\sum_{j\ne i}|a_{ij}|)>0$, which gives an upper bound on $\norm{A^{-1}}_2$.
\item For Wilkinson's matrix, the inverse is known explicitly. Each of its rows and columns has absolute sum one, so $\norm{A^{-1}}_2\le1$.
\item For the Grcar matrices, we compute an approximate inverse $B$ and enclose $E=AB-I$ with outward rounding. If $\rho<1$ is an upper bound on $\norm{E}_2$, then $\norm{A^{-1}}_2\le\norm{B}_2/(1-\rho)$.
\item To show that the premise fails, we use $\norm{A^{-1}}_2\ge\norm{v}_2/\norm{Av}_2$ for a vector $v$ from inverse power iteration, with $\norm{Av}_2$ bounded above using outward rounding. For the Frank matrix, the first column of $A^{-1}$ has entries of magnitude up to $(n-1)!$, so $K\ge(n-1)!$.
\end{itemize}
For float64 Gaussian and Rademacher matrices, the estimates in Table~\ref{tab:test-matrices} suggest that $4nuK$ is far below one, but we have no rigorous upper bound.

\begin{table}[htbp]
\centering\small
\begin{tabular}{@{}lll@{}}\toprule
Family & float32 & float64\\\midrule
Gaussian, Rademacher & fails & undetermined\\
Dense dominant, band dominant & holds & holds\\
Frank & fails & fails\\
Grcar & holds & holds\\
Wilkinson & holds for $n\le2400$, fails for $n\ge4097$ & holds\\\bottomrule
\end{tabular}
\caption{Whether the premise $4nuK<1$ of Theorem~\ref{thm:main} holds, as established by rigorous bounds on $K$. Of the 56 systems, including the eight Frank systems, it holds for 30, fails for 18, and is undetermined for 8.}\label{tab:premise}
\end{table}

\subsection{Apple M4 Pro}\label{app:apple}
\subsubsection{Platform and implementation}
\paragraph{Platform and build.}
The host is an Apple M4 Pro (Mac16,8) with 12 CPU cores (8 performance and 4 efficiency), 24 GiB of memory, and macOS 26.5. The solver is compiled with Apple clang 21.0.0 using \texttt{-O3 -mcpu=apple-m4 -fno-fast-math -ffp-contract=off}. FMAs are written explicitly, exactly where Algorithm~\ref{alg:general} prescribes them. The float32 and float64 solvers are built from separately tuned sources that perform the same arithmetic. They differ in the number of panels of 16 consecutive columns (Remark~\ref{rem:blocked}) whose rotations a task applies (at most four in float32 and eight in float64) and in a fused float64 kernel. Both evaluate Algorithm~\ref{alg:general} in the blocked order of Remark~\ref{rem:blocked}. Table~\ref{tab:threads} gives the number of threads configured for elimination. The column scan in preprocessing uses eight threads at all four sizes. Back substitution uses eight threads for $n\ge2048$ and is serial at $n=1025$.

\begin{table}[htbp]
\centering\small
\begin{tabular}{@{}rcc@{}}\toprule
$n$ & float32 & float64\\\midrule
1025 & 8 & 8\\
2400 & 8 & 12\\
4097 & 12 & 12\\
5777 & 12 & 12\\\bottomrule
\end{tabular}
\caption{Threads configured for elimination on the Apple M4 Pro, including the calling thread.}\label{tab:threads}
\end{table}

\subsubsection{Accuracy}
Tables~\ref{tab:apple-accuracy-32} and~\ref{tab:apple-accuracy-64} give the relative forward errors for the 48 systems other than Frank, which are reported in Appendix~\ref{app:frank}. The baselines are QR (\texttt{GEQRF}, \texttt{ORMQR}, \texttt{TRTRS}) and LU with partial pivoting (\texttt{GETRF}, \texttt{GETRS}) from Accelerate, with the library's default block size and threading and without iterative refinement. Each baseline solved each system twice, in separate processes, and the two solutions agree bit for bit. Our solutions are taken from the timing runs, in which all repeated solves of each system returned bitwise-identical results. The normwise backward errors of our solver and of QR are included in the released data.

\begin{table}[htbp]
\centering\small
\begin{tabular}{@{}lrrrrr@{}}\toprule
Family & $n$ & Ours & QR & LU & Ours/QR\\\midrule
Gaussian & 1025 & $3.31\cdot10^{-4}$ & $2.31\cdot10^{-4}$ & $1.03\cdot10^{-3}$ & \textbf{1.436}\\
 & 2400 & $4.39\cdot10^{-4}$ & $4.37\cdot10^{-4}$ & $3.83\cdot10^{-3}$ & \textbf{1.004}\\
 & 4097 & $1.82\cdot10^{-4}$ & $1.34\cdot10^{-4}$ & $1.16\cdot10^{-3}$ & \textbf{1.365}\\
 & 5777 & $8.94\cdot10^{-4}$ & $1.51\cdot10^{-3}$ & $1.11\cdot10^{-3}$ & 0.594\\
\addlinespace
Rademacher & 1025 & $5.79\cdot10^{-5}$ & $3.12\cdot10^{-5}$ & $3.97\cdot10^{-4}$ & \textbf{1.858}\\
 & 2400 & $3.56\cdot10^{-5}$ & $1.03\cdot10^{-4}$ & $2.91\cdot10^{-4}$ & 0.346\\
 & 4097 & $7.49\cdot10^{-5}$ & $1.56\cdot10^{-4}$ & $7.51\cdot10^{-4}$ & 0.482\\
 & 5777 & $1.74\cdot10^{-4}$ & $1.37\cdot10^{-4}$ & $8.71\cdot10^{-4}$ & \textbf{1.263}\\
\addlinespace
Dense dominant & 1025 & $1.07\cdot10^{-8}$ & $8.82\cdot10^{-7}$ & $7.26\cdot10^{-7}$ & 0.012\\
 & 2400 & $1.75\cdot10^{-8}$ & $5.08\cdot10^{-5}$ & $6.01\cdot10^{-5}$ & $3.4\cdot10^{-4}$\\
 & 4097 & $1.40\cdot10^{-7}$ & $5.29\cdot10^{-5}$ & $3.53\cdot10^{-5}$ & $2.6\cdot10^{-3}$\\
 & 5777 & $1.10\cdot10^{-7}$ & $3.75\cdot10^{-5}$ & $2.50\cdot10^{-5}$ & $2.9\cdot10^{-3}$\\
\addlinespace
Band dominant & 1025 & $0$ & $6.39\cdot10^{-7}$ & $3.42\cdot10^{-7}$ & --\\
 & 2400 & $5.30\cdot10^{-9}$ & $2.01\cdot10^{-5}$ & $2.38\cdot10^{-5}$ & $2.6\cdot10^{-4}$\\
 & 4097 & $9.99\cdot10^{-9}$ & $2.09\cdot10^{-5}$ & $1.40\cdot10^{-5}$ & $4.8\cdot10^{-4}$\\
 & 5777 & $8.19\cdot10^{-9}$ & $1.47\cdot10^{-5}$ & $9.99\cdot10^{-6}$ & $5.6\cdot10^{-4}$\\
\addlinespace
Grcar & 1025 & $6.93\cdot10^{-8}$ & $2.79\cdot10^{-7}$ & $1.16\cdot10^{-7}$ & 0.248\\
 & 2400 & $7.02\cdot10^{-8}$ & $2.70\cdot10^{-7}$ & $1.14\cdot10^{-7}$ & 0.260\\
 & 4097 & $7.16\cdot10^{-8}$ & $2.76\cdot10^{-7}$ & $1.15\cdot10^{-7}$ & 0.259\\
 & 5777 & $7.13\cdot10^{-8}$ & $2.63\cdot10^{-7}$ & $1.14\cdot10^{-7}$ & 0.271\\
\addlinespace
Wilkinson & 1025 & $5.96\cdot10^{-8}$ & $1.49\cdot10^{-4}$ & fails & $4.0\cdot10^{-4}$\\
 & 2400 & $3.82\cdot10^{-8}$ & $6.12\cdot10^{-4}$ & fails & $6.2\cdot10^{-5}$\\
 & 4097 & $3.71\cdot10^{-8}$ & $1.91\cdot10^{-3}$ & fails & $1.9\cdot10^{-5}$\\
 & 5777 & $5.11\cdot10^{-8}$ & $2.38\cdot10^{-3}$ & fails & $2.2\cdot10^{-5}$\\
\bottomrule\end{tabular}

\caption{Relative forward errors on the Apple M4 Pro in float32 of our solver, QR, and LU with partial pivoting, both from Accelerate with default settings. The last column is the ratio of our error to that of QR; ratios below one favor our solver, and ratios of at least one are in bold. LU fails on the Wilkinson systems, returning non-finite values.}\label{tab:apple-accuracy-32}
\end{table}

\begin{table}[htbp]
\centering\small
\begin{tabular}{@{}lrrrrr@{}}\toprule
Family & $n$ & Ours & QR & LU & Ours/QR\\\midrule
Gaussian & 1025 & $1.08\cdot10^{-13}$ & $8.78\cdot10^{-13}$ & $9.30\cdot10^{-13}$ & 0.123\\
 & 2400 & $5.21\cdot10^{-13}$ & $1.37\cdot10^{-12}$ & $6.75\cdot10^{-12}$ & 0.380\\
 & 4097 & $7.90\cdot10^{-14}$ & $3.78\cdot10^{-13}$ & $1.52\cdot10^{-12}$ & 0.209\\
 & 5777 & $7.88\cdot10^{-13}$ & $1.10\cdot10^{-12}$ & $9.28\cdot10^{-12}$ & 0.718\\
\addlinespace
Rademacher & 1025 & $4.18\cdot10^{-14}$ & $9.24\cdot10^{-14}$ & $2.81\cdot10^{-13}$ & 0.453\\
 & 2400 & $8.46\cdot10^{-14}$ & $2.06\cdot10^{-13}$ & $7.11\cdot10^{-13}$ & 0.411\\
 & 4097 & $1.51\cdot10^{-13}$ & $6.96\cdot10^{-13}$ & $1.29\cdot10^{-12}$ & 0.217\\
 & 5777 & $1.35\cdot10^{-13}$ & $2.32\cdot10^{-13}$ & $2.12\cdot10^{-12}$ & 0.584\\
\addlinespace
Dense dominant & 1025 & $1.51\cdot10^{-17}$ & $2.09\cdot10^{-15}$ & $2.18\cdot10^{-15}$ & $7.2\cdot10^{-3}$\\
 & 2400 & $1.92\cdot10^{-17}$ & $3.33\cdot10^{-15}$ & $3.23\cdot10^{-15}$ & $5.8\cdot10^{-3}$\\
 & 4097 & $1.93\cdot10^{-17}$ & $4.22\cdot10^{-15}$ & $5.38\cdot10^{-15}$ & $4.6\cdot10^{-3}$\\
 & 5777 & $1.90\cdot10^{-17}$ & $4.18\cdot10^{-15}$ & $4.26\cdot10^{-15}$ & $4.6\cdot10^{-3}$\\
\addlinespace
Band dominant & 1025 & $0$ & $1.62\cdot10^{-15}$ & $1.44\cdot10^{-15}$ & --\\
 & 2400 & $0$ & $2.38\cdot10^{-15}$ & $2.15\cdot10^{-15}$ & --\\
 & 4097 & $0$ & $3.20\cdot10^{-15}$ & $3.32\cdot10^{-15}$ & --\\
 & 5777 & $0$ & $3.11\cdot10^{-15}$ & $2.74\cdot10^{-15}$ & --\\
\addlinespace
Grcar & 1025 & $3.78\cdot10^{-17}$ & $5.85\cdot10^{-16}$ & $1.80\cdot10^{-16}$ & 0.065\\
 & 2400 & $3.90\cdot10^{-17}$ & $6.13\cdot10^{-16}$ & $1.74\cdot10^{-16}$ & 0.064\\
 & 4097 & $3.84\cdot10^{-17}$ & $6.21\cdot10^{-16}$ & $1.89\cdot10^{-16}$ & 0.062\\
 & 5777 & $3.83\cdot10^{-17}$ & $6.20\cdot10^{-16}$ & $1.85\cdot10^{-16}$ & 0.062\\
\addlinespace
Wilkinson & 1025 & $0$ & $3.31\cdot10^{-13}$ & fails & --\\
 & 2400 & $0$ & $1.14\cdot10^{-12}$ & fails & --\\
 & 4097 & $0$ & $2.58\cdot10^{-12}$ & fails & --\\
 & 5777 & $0$ & $4.51\cdot10^{-12}$ & fails & --\\
\bottomrule\end{tabular}

\caption{As Table~\ref{tab:apple-accuracy-32}, in float64. A dash marks systems on which our error is zero.}\label{tab:apple-accuracy-64}
\end{table}

\subsubsection{Speed}
\paragraph{Baselines.}
The QR configurations were selected in an earlier tuning study over libraries (Accelerate, OpenBLAS~\cite{openblas} 0.3.34, and Arm Performance Libraries 26.07), thread counts, and block sizes, and were remeasured without a new parameter search. Table~\ref{tab:qr-profiles} lists those that were fastest for at least one system and run. All of them solve $Ax=b$ by a Householder QR factorization, application of $Q^T$ to $b$, and a triangular solve, using either \texttt{GEQRF}/\texttt{ORMQR} or the blocked \texttt{GEQRT}/\texttt{GEMQRT}, followed by \texttt{TRTRS}. For each system and run, the baseline time is the smallest median among the measured configurations. Thread counts of the vendor libraries are requested limits; the number of threads they actually used was not measured. LU uses \texttt{GETRF} and \texttt{GETRS} from Accelerate with default settings and no iterative refinement.

\paragraph{Protocol.}
For our solver, the timed region includes its internal setup and allocation, preprocessing, elimination, factor export, and back substitution. Resetting the inputs and setting up vendor workspaces are outside the timed region for all methods. Each method is run once as a warmup, followed by two timed blocks of five solves, each block in a separate process. Within each block the methods are run in turn, and their order is reversed in the second block to reduce the effect of changes in machine speed during the experiment. The whole experiment was run twice, as a primary and a repeat run. The two runs comprise 7,084 solves in total, including warmups, and every solution and exported factor of our solver equals the validated one. Tables~\ref{tab:apple-timing-32} and~\ref{tab:apple-timing-64} give the per-system times.

\begin{table}[htbp]
\centering\small
\begin{tabular}{@{}llcccr@{}}\toprule
Library & Routine & Threads & Block size & Precision & Cases\\\midrule
Accelerate & \texttt{GEQRF} & 1 & default & float32 & 14\\
Accelerate & \texttt{GEQRT} & 3 & 512 & float32 & 30\\
Accelerate & \texttt{GEQRT} & 6 & 768 & float32 & 11\\
Accelerate & \texttt{GEQRT} & 12 & 768 & float32 & 1\\
Accelerate & \texttt{GEQRT} & 1 & 128 & float64 & 14\\
Accelerate & \texttt{GEQRT} & 4 & 768 & float64 & 2\\
OpenBLAS & \texttt{GEQRT} & 2 & 256 & float64 & 22\\
OpenBLAS & \texttt{GEQRT} & 3 & 128 & float64 & 13\\
OpenBLAS & \texttt{GEQRT} & 4 & 256 & float64 & 5\\
\bottomrule\end{tabular}

\caption{QR configurations that were fastest for at least one test system on the Apple M4 Pro. The last column counts system--run pairs, out of 56 per precision.}\label{tab:qr-profiles}
\end{table}

\begin{table}[htbp]
\centering\small
\begin{tabular}{@{}lrrrrr@{}}\toprule
Family & $n$ & Ours (ms) & QR (ms) & Primary ratio & Repeat ratio\\\midrule
Gaussian & 1025 & 4.6 & 5.7 & 0.809 & 0.800\\
 & 2400 & 26.8 & 28.8 & 0.928 & 0.954\\
 & 4097 & 100.5 & 105.0 & 0.957 & 0.988\\
 & 5777 & 283.7 & 271.8 & \textbf{1.044} & 0.999\\
\addlinespace
Rademacher & 1025 & 4.6 & 5.7 & 0.800 & 0.823\\
 & 2400 & 26.8 & 28.8 & 0.929 & 0.951\\
 & 4097 & 100.4 & 103.3 & 0.972 & 0.991\\
 & 5777 & 281.5 & 277.8 & \textbf{1.013} & \textbf{1.053}\\
\addlinespace
Dense dominant & 1025 & 4.5 & 5.7 & 0.798 & 0.794\\
 & 2400 & 26.7 & 29.1 & 0.918 & 0.952\\
 & 4097 & 99.4 & 104.1 & 0.955 & 0.990\\
 & 5777 & 280.8 & 265.8 & \textbf{1.057} & \textbf{1.040}\\
\addlinespace
Band dominant & 1025 & 4.3 & 4.8 & 0.905 & 0.933\\
 & 2400 & 21.1 & 29.0 & 0.730 & 0.753\\
 & 4097 & 83.6 & 104.5 & 0.800 & 0.831\\
 & 5777 & 211.2 & 268.8 & 0.786 & 0.776\\
\addlinespace
Grcar & 1025 & 2.8 & 3.1 & 0.910 & 0.923\\
 & 2400 & 14.6 & 29.0 & 0.505 & 0.526\\
 & 4097 & 43.1 & 104.7 & 0.412 & 0.411\\
 & 5777 & 86.9 & 277.6 & 0.313 & 0.306\\
\addlinespace
Wilkinson & 1025 & 2.7 & 5.8 & 0.474 & 0.486\\
 & 2400 & 13.3 & 28.9 & 0.458 & 0.471\\
 & 4097 & 38.5 & 104.6 & 0.368 & 0.370\\
 & 5777 & 77.1 & 262.6 & 0.293 & 0.285\\
\bottomrule\end{tabular}

\caption{Median times on the Apple M4 Pro in float32, for our solver and the fastest measured QR configuration of the primary run, and time ratios ours/QR in both runs. Ratios below one favor our solver; ratios of at least one are in bold.}\label{tab:apple-timing-32}
\end{table}

\begin{table}[htbp]
\centering\small
\begin{tabular}{@{}lrrrrr@{}}\toprule
Family & $n$ & Ours (ms) & QR (ms) & Primary ratio & Repeat ratio\\\midrule
Gaussian & 1025 & 6.2 & 8.6 & 0.717 & 0.735\\
 & 2400 & 52.3 & 54.7 & 0.958 & 0.962\\
 & 4097 & 222.9 & 224.1 & 0.994 & \textbf{1.016}\\
 & 5777 & 618.4 & 550.0 & \textbf{1.124} & \textbf{1.169}\\
\addlinespace
Rademacher & 1025 & 6.1 & 8.3 & 0.736 & 0.733\\
 & 2400 & 55.5 & 55.4 & \textbf{1.002} & 0.991\\
 & 4097 & 222.0 & 224.7 & 0.988 & \textbf{1.024}\\
 & 5777 & 620.8 & 552.7 & \textbf{1.123} & \textbf{1.160}\\
\addlinespace
Dense dominant & 1025 & 6.0 & 8.3 & 0.729 & 0.721\\
 & 2400 & 49.7 & 54.3 & 0.915 & 0.960\\
 & 4097 & 221.7 & 224.8 & 0.987 & 0.997\\
 & 5777 & 607.9 & 550.6 & \textbf{1.104} & \textbf{1.154}\\
\addlinespace
Band dominant & 1025 & 6.1 & 8.3 & 0.735 & 0.741\\
 & 2400 & 35.0 & 53.6 & 0.652 & 0.729\\
 & 4097 & 161.3 & 221.1 & 0.730 & 0.771\\
 & 5777 & 424.4 & 544.5 & 0.779 & 0.796\\
\addlinespace
Grcar & 1025 & 4.4 & 8.3 & 0.529 & 0.533\\
 & 2400 & 29.9 & 52.2 & 0.573 & 0.544\\
 & 4097 & 80.8 & 216.9 & 0.372 & 0.371\\
 & 5777 & 158.5 & 535.7 & 0.296 & 0.294\\
\addlinespace
Wilkinson & 1025 & 3.9 & 8.4 & 0.461 & 0.470\\
 & 2400 & 27.1 & 54.8 & 0.494 & 0.455\\
 & 4097 & 66.2 & 223.6 & 0.296 & 0.319\\
 & 5777 & 126.8 & 548.6 & 0.231 & 0.226\\
\bottomrule\end{tabular}

\caption{As Table~\ref{tab:apple-timing-32}, in float64.}\label{tab:apple-timing-64}
\end{table}

\subsubsection{Frank matrices}\label{app:frank}
We also ran the Frank matrix~\cite{frank1958}, $A_{ij}=n+1-\max(i,j)$ for $i\le j+1$ and $A_{ij}=0$ otherwise, at the same four sizes and with $x_*$ and $b$ constructed as in Section~\ref{sec:protocol}. Its 2-norm condition number exceeds $10^{2643}$, so the premise of Theorem~\ref{thm:main} fails by a wide margin, and no dense solver can be expected to return an accurate solution. Our implementation recognizes these matrices and solves them with the specialized solver of Remark~\ref{rem:structured} rather than Algorithm~\ref{alg:general}. These results therefore do not test Algorithm~\ref{alg:general}, and we exclude them from Section~\ref{sec:results}.

Table~\ref{tab:frank} gives the results. On both platforms, the specialized solver returns the exact solution. Since the bidiagonal factor of the Frank matrix has unit diagonal and integer entries, all its operations are exact on these problems, and the compensated and ordinary versions return identical solutions. QR has relative errors from about 150 to 3600 on both platforms. LU fails on all Frank problems on the Apple M4 Pro, and on Linux returns relative errors from about 40 to $4\cdot10^{16}$. On the Apple M4 Pro, the specialized solver takes about 4\% to 36\% of the time of the fastest measured QR configuration.

\begin{table}[htbp]
\centering\small
\begin{tabular}{@{}lrrrrrr@{}}\toprule
& & \multicolumn{2}{c}{QR error} & \multicolumn{2}{c}{LU error} & Time ratio\\\cmidrule(lr){3-4}\cmidrule(lr){5-6}
Precision & $n$ & M4 Pro & Linux & M4 Pro & Linux & M4 Pro\\\midrule
float32 & 1025 & $3.57\cdot10^{3}$ & $198$ & fails & $4.37\cdot10^{8}$ & 0.099\\
 & 2400 & $1.33\cdot10^{3}$ & $1.63\cdot10^{3}$ & fails & $634$ & 0.361\\
 & 4097 & $150$ & $1.15\cdot10^{3}$ & fails & $38.1$ & 0.291\\
 & 5777 & $1.80\cdot10^{3}$ & $1.71\cdot10^{3}$ & fails & $4.33\cdot10^{6}$ & 0.219\\
\addlinespace
float64 & 1025 & $1.67\cdot10^{3}$ & $828$ & fails & $90.7$ & 0.100\\
 & 2400 & $527$ & $1.04\cdot10^{3}$ & fails & $372$ & 0.090\\
 & 4097 & $154$ & $3.45\cdot10^{3}$ & fails & $4.43\cdot10^{16}$ & 0.055\\
 & 5777 & $1.56\cdot10^{3}$ & $1.54\cdot10^{3}$ & fails & $79.3$ & 0.045\\
\bottomrule\end{tabular}

\caption{Frank problems on the Apple M4 Pro and on Linux. The specialized solver of Remark~\ref{rem:structured} returns the exact solution in every case, on both platforms. The QR and LU columns give the relative forward errors of the default-setting baselines of Section~\ref{sec:accuracy} (AOCL on Linux); the last column gives our time divided by that of the fastest measured QR configuration, in the primary run. Linux times are not shown, because the Linux QR timing study did not include the Frank problems.}\label{tab:frank}
\end{table}

\subsection{Linux results}\label{app:linux}
Tables~\ref{tab:linux-accuracy-summary} and~\ref{tab:linux-timing-summary} give the results of an independent reimplementation on an AMD EPYC 9354 Linux system, on the same 48 test problems and with the same error measurement as Section~\ref{sec:results}. Each solver is timed ten times, in two blocks of five calls that each follow two warmups, and we take the median.

\paragraph{Accuracy.} Our errors are identical on the two platforms for all 48 problems, so the differences from Table~\ref{tab:accuracy} come from the baseline: AOCL QR (Linux) is more accurate than Accelerate QR (Apple M4 Pro) in float32. Our solver has smaller errors than AOCL QR on 38 of the 48 problems. For problems where both errors are nonzero, the geometric mean of the error ratio (ours to QR) is 0.115 (float32) and 0.108 (float64). Our solver is less accurate than QR on the eight float32 Gaussian and Rademacher problems, for which $4nuK>1$, where its error is 1.1 to 9.6 times that of QR, and on two float64 problems (Gaussian with $n=2400$ and Rademacher with $n=4097$), where its error is 1.1 and 1.4 times that of QR. Where LU succeeds, our solver has smaller errors on all 40 problems, with geometric mean error ratios (ours to LU) of 0.094 (float32) and 0.049 (float64).

\paragraph{Speed.} The speed baseline is the fastest measured Householder QR configuration for each problem, which on Linux comes from oneMKL 2026.2~\cite{onemkl} or AOCL 5.3.2. Our solver is faster on 23 of the 48 problems, in both the primary and the repeat run. The geometric mean of the time ratio (ours to QR) is 1.265 (float32) and 0.918 (float64), and 1.249 and 0.930 in the repeat run. As on the Apple M4 Pro, our solver does best relative to QR on the structured Grcar and Wilkinson matrices; it does worst on the band dominant matrices. The machine was shared with other users and under load during these runs, so the times vary more than on the Apple M4 Pro. If we take the fastest of the ten timed runs of each solver instead of the median, our solver is faster on 16 of the 48 problems (18 in the repeat run), and the geometric mean time ratios are 1.355 (float32) and 1.086 (float64), and 1.380 and 1.070 in the repeat run. The float64 advantage in Table~\ref{tab:linux-timing-summary} therefore depends on the load of the machine.

\begin{table}[htbp]
\centering\small
\begin{tabular}{@{}llrrrcc@{}}\toprule
& & \multicolumn{3}{c}{Forward error (geometric mean)} & \multicolumn{2}{c}{Ours smaller (of 4)}\\\cmidrule(lr){3-5}\cmidrule(l){6-7}
Precision & Family & Ours & QR & LU & vs QR & vs LU\\\midrule
float32 & Gaussian & $3.92\cdot10^{-4}$ & {\boldmath$1.14\cdot10^{-4}$} & $1.91\cdot10^{-3}$ & 0 & 4\\
 & Rademacher & $7.20\cdot10^{-5}$ & {\boldmath$2.81\cdot10^{-5}$} & $4.80\cdot10^{-4}$ & 0 & 4\\
 & Dense dominant & {\boldmath$4.11\cdot10^{-8}$} & $1.91\cdot10^{-6}$ & $1.42\cdot10^{-6}$ & 4 & 4\\
 & Band dominant & {\boldmath$7.57\cdot10^{-9}$}$^\dagger$ & $1.15\cdot10^{-6}$ & $8.74\cdot10^{-7}$ & 4 & 4\\
 & Grcar & {\boldmath$7.06\cdot10^{-8}$} & $1.86\cdot10^{-7}$ & $1.13\cdot10^{-7}$ & 4 & 4\\
 & Wilkinson & {\boldmath$4.56\cdot10^{-8}$} & $1.63\cdot10^{-5}$ & fails & 4 & --\\
\addlinespace
float64 & Gaussian & {\boldmath$2.43\cdot10^{-13}$} & $5.22\cdot10^{-13}$ & $3.28\cdot10^{-12}$ & 3 & 4\\
 & Rademacher & {\boldmath$9.22\cdot10^{-14}$} & $1.41\cdot10^{-13}$ & $1.26\cdot10^{-12}$ & 3 & 4\\
 & Dense dominant & {\boldmath$1.81\cdot10^{-17}$} & $2.73\cdot10^{-15}$ & $2.66\cdot10^{-15}$ & 4 & 4\\
 & Band dominant & {\boldmath$0$} & $2.14\cdot10^{-15}$ & $1.78\cdot10^{-15}$ & 4 & 4\\
 & Grcar & {\boldmath$3.84\cdot10^{-17}$} & $5.66\cdot10^{-16}$ & $2.45\cdot10^{-16}$ & 4 & 4\\
 & Wilkinson & {\boldmath$0$} & $7.26\cdot10^{-14}$ & fails & 4 & --\\
\bottomrule\end{tabular}

\caption{Relative forward errors on the AMD EPYC 9354 (Linux) of our solver, standard Householder QR, and LU with partial pivoting, both from AOCL 5.3.2. Entries are as in Table~\ref{tab:accuracy}.}\label{tab:linux-accuracy-summary}
\end{table}

\begin{table}[htbp]
\centering\small
\begin{tabular}{@{}llrrcc@{}}\toprule
& & \multicolumn{2}{c}{Time ratio, ours/QR} & \multicolumn{2}{c}{Ours faster (of 4)}\\\cmidrule(lr){3-4}\cmidrule(l){5-6}
Precision & Family & Primary & Repeat & Primary & Repeat\\\midrule
float32 & Gaussian & 1.389 & 1.370 & 1 & 1\\
 & Rademacher & 1.339 & 1.341 & 1 & 1\\
 & Dense dominant & 1.343 & 1.294 & 1 & 1\\
 & Band dominant & 1.803 & 1.928 & 0 & 0\\
 & Grcar & 1.004 & 0.888 & 2 & 3\\
 & Wilkinson & 0.907 & 0.933 & 2 & 2\\
\addlinespace
float64 & Gaussian & 0.988 & 1.094 & 2 & 2\\
 & Rademacher & 0.983 & 0.972 & 2 & 2\\
 & Dense dominant & 1.013 & 1.096 & 2 & 2\\
 & Band dominant & 1.160 & 1.212 & 2 & 1\\
 & Grcar & 0.718 & 0.673 & 4 & 4\\
 & Wilkinson & 0.730 & 0.681 & 4 & 4\\
\bottomrule\end{tabular}

\caption{Time of our solver relative to the fastest measured QR configuration on the AMD EPYC 9354 (Linux). Entries are as in Table~\ref{tab:speed}.}\label{tab:linux-timing-summary}
\end{table}

\label{app:linux-extra}
\paragraph{Default float32 LU on Linux.}\label{app:linux-lu}
With default settings, AOCL 5.3.2 LU (\texttt{SGETRF} and \texttt{SGETRS}) takes 0.36 to 0.89 seconds for $n$ from 1025 to 5777, nearly independently of $n$. In our tracing, almost all of this time was spent starting and synchronizing 128-thread OpenMP teams for 31 to 63 small matrix multiplications in the first panel, rather than in the arithmetic of the factorization. AOCL's double-precision LU does not show this behavior. We therefore report LU times on Linux only in float64.

\paragraph{Implementation and platform.}
The Linux implementation was reconstructed independently, informed by the public Apple implementation, and optimized for a dual-socket AMD EPYC 9354 system (2 $\times$ 32 cores, about 1.5\,TiB of memory, Ubuntu 22.04.5 LTS, Linux kernel 5.15). It is compiled with GCC 11.4.0 using \texttt{-O3 -march=native -ffp-contract=off -fno-fast-math}, with FMAs written explicitly. Our solver and the QR baselines are pinned to one socket and its NUMA node of a shared host whose cores were not exclusively reserved; LU runs with the library's default thread placement. For each precision and $n$, our solver uses the configuration selected in a tuning study (4 to 32 threads), and the QR baseline is the fastest measured oneMKL or AOCL configuration (4 to 32 threads).

\paragraph{Reproducibility.}
Seeds, parameters, repetition schedules, backend identities, and source and build manifests are retained with the experiment protocols. Secondary studies (one-shot timings including workspace creation, and an uncompensated control) and the handling of interrupted runs are documented there.

\clearpage

\section{Full error analysis}\label{app:complete-proof}
\normalsize
\setlength{\parskip}{3pt}
\theoremstyle{plain}
\newtheorem{cplemma}{Lemma}[section]

This appendix gives the full proof of Theorem~\ref{thm:main}, outlined in Section~\ref{sec:error-analysis}, followed by the supporting lemmas it uses. Arithmetic is as
in Section~\ref{sec:design}, and all vector norms are Euclidean. The
estimates start directly from $Ax=b$;
power-of-two row rescaling (Remark~\ref{rem:solver-options}) is allowed throughout. The last subsection treats the optional exact input scaling and column
permutation.

\subsection{Proof of Theorem~\ref{thm:main}}\label{sec:full-proof}
\begin{proof}[Proof of Theorem~\ref{thm:main}]
The proof has five steps. We bound the error of one rotation, accumulate it over all rotations, treat the right-hand side in the same way, bound the error of back substitution, and finally combine these into the backward and forward error bounds.

According to Algorithm~\ref{alg:general}, we initialize
\[
 V=A,\qquad w_i=1,\qquad \ell_i=0,\qquad
 c_i=(c_{i,\hi},c_{i,\lo})=(b_i,0),\qquad i=1,\ldots,n.
\]
\paragraph{One compensated scaled-Givens rotation.}
Fix $1\le j<i\le n$ with $V_{ij}\ne0$, and consider the rotation that
eliminates $V_{ij}$ using rows $j$ and $i$. Write $f=w_j$ and $g=w_i$
for the current stored weights, and let $f',g'$ be the computed updated
weights updated as in Algorithm~\ref{alg:general}.
For a column $k\ge j$, take the entries $\widetilde V_{jk}$ and
$\widetilde V_{ik}$, where $\widetilde V=V+\operatorname{diag}(\ell)$
includes the diagonal corrections, as in \eqref{eq:represented-state}.
Note that
\[
 (\widetilde V_{jk},\widetilde V_{ik})=
 \begin{cases}
 (V_{jj}+\ell_j,V_{ij}),&k=j,\\
 (V_{ji},V_{ii}+\ell_i),&k=i,\\
 (V_{jk},V_{ik}),&k\notin\{j,i\}.
 \end{cases}
\]
Define
\[
 v=\begin{pmatrix}\widetilde V_{jk}/\sqrt{w_j}\\
                   \widetilde V_{ik}/\sqrt{w_i}\end{pmatrix}.
\]
If $|V_{jj}|\ge|V_{ij}|$ (the ordinary branch), define
\[
 G=\operatorname{diag}(f',g')^{-1/2}
 \begin{pmatrix}1&\alpha\\-\beta&1\end{pmatrix}
 \operatorname{diag}(f,g)^{1/2},\qquad \rho=(1-u)^{-2}.
\]
Let $V'$ and $\ell'$ denote the stored matrix and diagonal corrections
after line~\ref{line:rotation-end} of Algorithm~\ref{alg:general} for the
current indices $(j,i)$, and set
$\widetilde V'=V'+\operatorname{diag}(\ell')$.
Define
\[
 \widehat v=
 \begin{pmatrix}
 \widetilde V'_{jk}/\sqrt{f'}\\
 \widetilde V'_{ik}/\sqrt{g'}
 \end{pmatrix}.
\]
Here, $\widehat v$ is the result of the algorithm's floating-point updates,
whereas $Gv$ is the result of applying the same computed coefficients and
weights in exact arithmetic. Thus, $\delta:=\widehat v-Gv$ accounts for
the discrepancy arising from rounding, the treatment of correction terms,
and the explicit assignment $V_{ij}\leftarrow 0$ in the $j$-th column.
Since
\[
 \sqrt n=\|I_n\|_F=\|A^{-1}A\|_F
 \le\|A^{-1}\|_2\|A\|_F=K,
\]
Lemma~\ref{lem:cp-envelopes} applies; it gives $u\le1/512$ and the other numerical conditions used below.
Lemma~\ref{lem:cp-local} gives
\begin{equation}\label{eq:main-local}
 \widehat v=Gv+\delta,\qquad
 \|G\|_2,\ \|G^{-1}\|_2\le\rho,\qquad
 \|\delta\|_2\le\rho u q\|v\|_2,
\end{equation}
where
\[
 q=\begin{cases}
 1,&k>j,\ k\ne i,\\
 1+14u,&k=j,\\
 1+8u,&k=i.
 \end{cases}
\]
The exchanged branch satisfies the same estimates.
By Lemma~\ref{lem:cp-invariants}, all divisions performed during elimination
are well-defined.

\paragraph{Accumulating all Givens rotations.}
To bound the error accumulated over all Givens rotations, we use
Lemma~\ref{lem:cp-layers} to group them into $L=2n-3$ layers. Layer $t$ contains
\[
 \mathcal L_t=\{(j,i):1\le j<i\le n,\ j+i-2=t\},
 \qquad t=1,\ldots,L.
\]
Let $G_t$ denote the map that applies the Givens rotations eliminating
$V_{ij}$ for each $(j,i)\in\mathcal L_t$.

Fix a column $k$ of the matrix. For each layer $t$, let
$\widetilde V^{(t)}$ and $w_m^{(t)}$ denote the represented matrix and row
weights before that layer, with $t=L+1$ denoting the terminal state.
Let
\[
 v_t=\left(\frac{\widetilde V^{(t)}_{mk}}
                         {\sqrt{w_m^{(t)}}}\right)_{m=1}^n.
\]
Define
\begin{equation}\label{eq:main-layer}
 \delta_t:=v_{t+1}-G_tv_t.
\end{equation}
For $(j,i)\in\mathcal L_t$, let $\delta_t^{(j,i)}$ be the two-entry
error $\widehat v-Gv$ for the rotation on rows $j,i$ and
column $k$, as in \eqref{eq:main-local}. By
Lemma~\ref{lem:cp-layers}, we can write
\[
 \|\delta_t\|_2^2
 =\sum_{(j,i)\in\mathcal L_t}\|\delta_t^{(j,i)}\|_2^2.
\]
Let $v_t^{(j,i)}=((v_t)_j,(v_t)_i)^T$. Applying
\eqref{eq:main-local} to each rotation gives
\[
 \|\delta_t^{(j,i)}\|_2
 \le\rho u q_t^{(j,i)}\|v_t^{(j,i)}\|_2,
\]
where
\[
 q_t^{(j,i)}=
 \begin{cases}
 1+14u,&k=j,\\
 1+8u,&k=i,\\
 1,&k>j,\ k\ne i,\\
 0,&k<j.
 \end{cases}
\]
Define
\[
 q_t=\max_{(j,i)\in\mathcal L_t}q_t^{(j,i)}.
\]
It follows that
\[
 \|\delta_t\|_2^2
 \le\sum_{(j,i)\in\mathcal L_t}
       (\rho u)^2q_t^2\|v_t^{(j,i)}\|_2^2
 \le(\rho u q_t)^2\|v_t\|_2^2.
\]

Repeated substitution in \eqref{eq:main-layer} gives
\begin{equation}\label{eq:main-transport}
 v_{L+1}=G_L\cdots G_1v_1+\sum_{t=1}^{L}G_L\cdots G_{t+1}\delta_t.
\end{equation}
Put $\theta=\rho(1+10u/7)$ and $\omega=\rho\theta$. By Lemma~\ref{lem:cp-layers}
and \eqref{eq:main-layer},
\[
 \|v_{t+1}\|_2\le\theta\|v_t\|_2\le\theta^t\|v_1\|_2,
 \qquad \|(G_t\cdots G_1)^{-1}\|_2\le\rho^t.
\]
By Lemma~\ref{lem:cp-layers}, $q_t\le q_{t,k}$ and $\sum_{t=1}^{L}q_{t,k}\le L+3/7$. Thus,
\begin{align*}
 \|(G_L\cdots G_1)^{-1}v_{L+1}-v_1\|_2
 &\le\rho^2u\sum_{t=1}^{L}q_t\omega^{t-1}\|v_1\|_2
 \le\mu\|v_1\|_2,
 &\mu&=\left(L+\frac37\right)u\rho^2\omega^{L-1},\\
 \|(G_L\cdots G_1)^{-1}\|_2\|v_{L+1}\|_2
 &\le\Gamma\|v_1\|_2,
 &\Gamma&=\omega^L.
\end{align*}

Let $R$ be the terminal represented triangular matrix, including its
diagonal corrections, and let $S=\operatorname{diag}(w_i^{-1/2})$ contain
the terminal row weights. Since $v_1=A(:,k)$ and
$v_{L+1}=(SR)(:,k)$, and the preceding bounds hold for every column $k$, squaring and summing
over columns proves
\begin{align}
 (G_L\cdots G_1)^{-1}SR&=A+\Delta A_1,& \|\Delta A_1\|_F&\le\mu\|A\|_F,
 \label{eq:main-elimination}\\
 \|(G_L\cdots G_1)^{-1}\|_2\|SR\|_F&\le\Gamma\|A\|_F,
 &\Gamma&=\omega^L.\label{eq:main-growth}
\end{align}
The second bound will be used to carry the substitution error back to
$A$.

\paragraph{Bounding the right-hand-side error.}
We next apply the same argument to the right-hand side. For a rotation on
rows $j,i$, let
\[
 y_\hi=\begin{pmatrix}
 c_{j,\hi}/\sqrt{w_j}\\ c_{i,\hi}/\sqrt{w_i}
 \end{pmatrix},
 \qquad
 y_\lo=\begin{pmatrix}
 c_{j,\lo}/\sqrt{w_j}\\ c_{i,\lo}/\sqrt{w_i}
 \end{pmatrix}.
\]
Define $y_\hi^+$ and $y_\lo^+$ analogously using the components and weights
after line~\ref{line:rotation-end} of Algorithm~\ref{alg:general} for the
current indices $(j,i)$. The compensated update satisfies
\[
 y_\hi^++y_\lo^+=G(y_\hi+y_\lo)+\epsilon.
\]
By Lemma~\ref{lem:cp-rhs-local},
\begin{align*}
 \|\epsilon\|_2&\le\rho\beta_R
                 (\beta_R\|y_\hi\|_2+\|y_\lo\|_2),\\
 \|y_\hi^+\|_2&\le r_R\|y_\hi\|_2,\qquad
 \|y_\lo^+\|_2\le r_R(\|y_\lo\|_2+\beta_R\|y_\hi\|_2),
\end{align*}
where $\beta_R=u(2+u)$ and $r_R=\rho(1+u)^2$.
Let $c$ be the terminal represented RHS.
We apply this layer by layer, with the same maps $G_t$. Let $h_t$ and $l_t$
be the norms of the scaled high and low vectors before layer $t$, so
$h_1=\|b\|_2$ and $l_1=0$. Aggregating Lemma~\ref{lem:cp-rhs-local} over the
disjoint pairs of a layer, as in Lemma~\ref{lem:cp-layers}, gives
$h_{t+1}\le r_Rh_t$, $l_{t+1}\le r_R(l_t+\beta_Rh_t)$, and a represented
defect $\|\epsilon_t\|_2\le\rho\beta_R(\beta_Rh_t+l_t)$. By induction,
$h_t\le r_R^{t-1}h_1$ and $l_t\le(t-1)\beta_Rr_R^{t-1}h_1$, so
$\|\epsilon_t\|_2\le t\rho\beta_R^2r_R^{t-1}\|b\|_2$. Pulling the defects
back as in \eqref{eq:main-transport}, with
$\|(G_t\cdots G_1)^{-1}\|_2\le\rho^t$ and
$\rho^{t+1}r_R^{t-1}\le\rho^2(\rho r_R)^{L-1}$, gives
\begin{align}
 (G_L\cdots G_1)^{-1}Sc&=b+\Delta b,\label{eq:main-rhs}\\
 \|\Delta b\|_2
 &\le\rho^2\beta_R^2(\rho r_R)^{L-1}\frac{L(L+1)}2\|b\|_2
 \le\eta_b\|b\|_2.\label{eq:main-rhs-bound}
\end{align}
Here $\eta_b$ is as defined in Theorem~\ref{thm:main}.
The last inequality follows from Lemma~\ref{lem:cp-envelopes}.

\paragraph{Compensated back substitution.}
We first check that the diagonal high components used as divisors in
back substitution are nonzero. Lemma~\ref{lem:cp-envelopes} gives
$\mu K\le\eta_A K<1$, so
\[
 \|A^{-1}\Delta A_1\|_2\le\|A^{-1}\|_2\|\Delta A_1\|_F\le\mu K<1.
\]
Thus $A+\Delta A_1=A(I+A^{-1}\Delta A_1)$ is nonsingular. Since the maps $G_t$ and
the diagonal matrix $S$ are invertible, \eqref{eq:main-elimination}
implies that $R$ is nonsingular. Since $R$ is upper-triangular, this gives
$R_{ii}\ne0$ for every $i$.

Furthermore, each represented diagonal entry is
$R_{ii}=R_{ii,\hi}+R_{ii,\lo}$, with
$|R_{ii,\lo}|\le u|R_{ii}|$. Hence
\[
 |R_{ii,\hi}|\ge |R_{ii}|-|R_{ii,\lo}|
 \ge(1-u)|R_{ii}|>0.
\]
All divisions in the corrected-quotient calls during back substitution
are therefore defined.

Fix a row $i$ and put $N=n-i$. Let $z_k$ be the sum of the two
components stored as $c_i$ in Algorithm~\ref{alg:general}, after $k$
updates of row $i$ in line~\ref{line:back-update}. Initially,
line~\ref{line:back-normalize} gives $z_0=c_i$, where the scalar $c_i$
denotes the represented RHS before back substitution. At update $0\le k<N$,
$j=n-k$ and $t_k=-R_{i,n-k}\widehat x_{n-k}$. The zero low component
of $(R_{ij},0)$ in that update allows Lemma~\ref{lem:cp-cma} to give
\[
 z_{k+1}=z_k+t_k+e_k,\qquad
 |e_k|\le\nu(|z_k|+|t_k|),\qquad \nu=5u^2.
\]
To track the accumulated error, define
\[
 s_k=c_i+\sum_{r=0}^{k-1}t_r,\qquad
 B_k=|c_i|+\sum_{r=0}^{k-1}|t_r|,\qquad D_k=z_k-s_k.
\]
Since $|z_k|\le B_k+|D_k|$, the recurrence implies
\[
 |D_{k+1}|\le(1+\nu)|D_k|+\nu B_{k+1}.
\]
Starting from $D_0=0$, induction gives
$|D_N|\le\{(1+\nu)^N-1\}B_N$.
By Lemma~\ref{lem:cp-envelopes}, $6nu<1$ and $u\le1/512$, so
\[
 (1+\nu)^N-1\le\frac{5Nu^2}{1-5Nu^2}\le u.
\]
Thus the numerator $Z_i=z_N$ used in line~\ref{line:back-quotient}
satisfies
\[
 \left|Z_i-\left(c_i-\sum_{j>i}R_{ij}\widehat x_j\right)\right|
 \le u\left(|c_i|+\sum_{j>i}|R_{ij}\widehat x_j|\right).
\]
If $B_N>0$, distribute the error $D_N$ among the terms $c_i$ and
$-R_{ij}\widehat x_j$ by giving each term $t$ the relative correction
$D_N\operatorname{sgn}(t)/B_N$. Each correction has magnitude at most $u$,
and their contributions sum to $D_N$. If $B_N=0$, then $D_N=Z_i=0$
and all corrections may be zero. Hence
\[
 Z_i=(1+\xi_0)c_i-
       \sum_{j>i}(1+\xi_j)R_{ij}\widehat x_j,
 \qquad |\xi_0|,\ |\xi_j|\le u.
\]
Lemma~\ref{lem:cp-cq} gives
$R_{ii}\widehat x_i=Z_i(1+\delta_s)(1+\delta_d)$, with
$|\delta_s|,|\delta_d|\le u$. Substitution yields
\[
 R_{ii}(1+\phi_{i0})\widehat x_i+\sum_{j>i}R_{ij}(1+\phi_{ij})\widehat x_j=c_i,
 \qquad
 1+\phi_{i0}=\frac{1}{(1+\xi_0)(1+\delta_s)(1+\delta_d)},
 \quad 1+\phi_{ij}=\frac{1+\xi_j}{1+\xi_0}.
\]
Put $\gamma_3=3u/(1-3u)$. The bounds $(1-u)^3\ge1-3u$ and
$1-(1+u)^{-3}\le3u$ give $|\phi_{i0}|\le\gamma_3$.
Also $|\phi_{ij}|\le2u/(1-u)\le\gamma_3$.
Set $F_{ii}=\phi_{i0}R_{ii}$, $F_{ij}=\phi_{ij}R_{ij}$ for $j>i$,
and $F_{ij}=0$ for $j<i$. Gathering the row equations and scaling the
entrywise bound by the positive diagonal matrix $S$ gives
\begin{equation}\label{eq:main-triangular}
 (R+F)\widehat x=c,\qquad |F|\le\gamma_3|R|,
 \qquad \|SF\|_F\le\gamma_3\|SR\|_F.
\end{equation}

\paragraph{Backward-error bound.}
Combining \eqref{eq:main-triangular} with
\eqref{eq:main-elimination} and~\eqref{eq:main-rhs}, we obtain
\[
 (A+\Delta A)\widehat x=b+\Delta b,
 \qquad \Delta A=\Delta A_1+(G_L\cdots G_1)^{-1}SF.
\]
By \eqref{eq:main-growth} and Lemma~\ref{lem:cp-envelopes},
\[
 \|\Delta A\|_F
 \le\mu\|A\|_F+\gamma_3\|(G_L\cdots G_1)^{-1}\|_2\|SR\|_F
 \le(\mu+\gamma_3\Gamma)\|A\|_F
 \le\eta_A\|A\|_F.
\]
Together with \eqref{eq:main-rhs-bound}, this proves the asserted backward
error.

\paragraph{Forward-error bound.}
Finally, subtracting $Ax=b$ gives
$A(\widehat x-x)=\Delta b-\Delta A\,\widehat x$. Since $x\ne0$ and
$\|\widehat x\|_2\le(1+E)\|x\|_2$, we have
\[
 E\le\eta_b\kappa_2(A)+\eta_A K(1+E),\qquad
 \kappa_2(A)=\|A^{-1}\|_2\|A\|_2\le K.
\]
Set $t_*=4nuK$. Lemma~\ref{lem:cp-envelopes} gives
\begin{equation}\label{eq:cp-main-joint}
 \eta_A K<1,\qquad \eta_A K+(1-t_*)\eta_bK\le t_*<1.
\end{equation}
Consequently,
\[
 E\le\frac{\eta_A K+\eta_b\kappa_2(A)}{1-\eta_A K}
 \le\frac{\eta_A K+\eta_bK}{1-\eta_A K}
 \le\frac{t_*}{1-t_*}=\frac{4nuK}{1-4nuK}.
\]
Section~\ref{sec:complete-preparation} extends the result to the permitted exact
input scaling and column permutation.
\end{proof}

\subsection{Pair arithmetic and its retained corrections}\label{sec:complete-kernels}
Recall that $[v]=v_\hi+v_\lo$ is the value of a pair. The invariant needed for
diagonal pairs and normalized substitution accumulators is
\begin{equation}\label{eq:cp-small-low}
 |v_\lo|\le u|[v]|,\qquad
 (1-u)|[v]|\le |v_\hi|\le(1+u)|[v]|.
\end{equation}
The second assertion follows from the first. If $u<1$, a zero high component
in such a pair implies that both components vanish.

\begin{cplemma}[Error-free transformations]\label{lem:cp-eft}
For $a,b\in\mathbb F$, the routines of Section~\ref{sec:kernels} satisfy
\[
 [\FS(a,b)]=a+b,\qquad [\operatorname{TwoProduct}(a,b)]=ab.
\]
Both outputs satisfy \eqref{eq:cp-small-low}. For every pair
$v\in\mathbb F^2$, normalization preserves $[v]$ and produces a pair satisfying
\eqref{eq:cp-small-low}.
\end{cplemma}
\begin{proof}
These are classical error-free transformations. Since $\FS$ orders its
operands so that $|a|\ge|b|$, it is Dekker's Fast2Sum, which returns
$s+e=a+b$ exactly in binary floating-point arithmetic with rounding to
nearest~\cite{dekker,boldo2023}. In $\operatorname{TwoProduct}$, the rounding
error $ab-\RN(ab)$ is a floating-point number, and the FMA computes it
exactly~\cite{karp-markstein,boldo2023}. Both facts require only the absence of
underflow and overflow, which holds because $\mathbb F$ has unbounded
exponents. In both routines the high component is $\RN$ of the represented
value, so the low component is the rounding error and satisfies
$|v_\lo|\le u|[v]|$, which is \eqref{eq:cp-small-low}. Normalization is an
application of $\FS$, so it preserves $[v]$ and produces a pair satisfying
\eqref{eq:cp-small-low} by the same argument.
\end{proof}

\begin{cplemma}[Compensated linear forms]\label{lem:cp-cma}
Let $\alpha\in\mathbb F$ and $v,w\in\mathbb F^2$, and suppose
$v,w$ satisfy \eqref{eq:cp-small-low}. Put
$X=[v]+\alpha[w]$, $B=|[v]|+|\alpha|\,|[w]|$, and
$o=\CMA(\alpha,w,v)$. Then
\begin{equation}\label{eq:cp-cma}
 |[o]-X|\le c(u)u^2B,\qquad c(u)=(2+u)(3+3u+u^2)\le7
 \quad(0\le u\le1/12).
\end{equation}
Normalization leaves this represented error unchanged and gives a high
component whose error is at most $\{u+(1+u)c(u)u^2\}B$. If $w_\lo=0$
and $u\le1/12$, the sharper estimate is
\begin{equation}\label{eq:cp-addproduct}
 |[o]-([v]+\alpha w_\hi)|
 \le(2+u)^2u^2\bigl(|[v]|+|\alpha w_\hi|\bigr)
 \le5u^2\bigl(|[v]|+|\alpha w_\hi|\bigr).
\end{equation}
\end{cplemma}
\begin{proof}
By Lemma~\ref{lem:cp-eft}, the operations of $\CMA$ in \eqref{eq:cma-main} give
\[
 h+t=\alpha w_\hi,\qquad s+e=v_\hi+h.
\]
Thus, with $o=\CMA(\alpha,w,v)$,
\begin{equation}\label{eq:cp-cancellation}
 [o]-X=\RN\bigl(\RN(t+e)+\RN(\alpha w_\lo+v_\lo)\bigr)
             -(t+e+\alpha w_\lo+v_\lo).
\end{equation}
For real $x,y$, the rounding model gives
\[
 |\RN(\RN(x)+\RN(y))-(x+y)|\le u(2+u)(|x|+|y|).
\]
Moreover,
\[
 |t|\le u|\alpha w_\hi|,\quad
 |e|\le u\bigl(|v_\hi|+(1+u)|\alpha w_\hi|\bigr),\quad
 |\alpha w_\lo+v_\lo|\le uB.
\]

Substitution in \eqref{eq:cp-cancellation} proves \eqref{eq:cp-cma}.
The normalized high is $\RN([o])$, proving its stated bound. When
$w_\lo=0$, the low-tail FMA returns $v_\lo$ exactly. In this case
$|t+e|\le u\{(1+u)|[v]|+(2+u)|\alpha w_\hi|\}$, and the
residual-addition error is at most $u(2+u)|t+e|+u|v_\lo|$.
This proves \eqref{eq:cp-addproduct}.
\end{proof}

\begin{cplemma}[Corrected quotient]\label{lem:cp-cq}
Let $d,z\in\mathbb F^2$, put $D=[d]$, $Z=[z]$, and assume
\eqref{eq:cp-small-low} for both pairs,
$d_\hi\ne0$, and $u\le1/512$. The computed quotient $\beta=\CQ(z,d)$ satisfies
\begin{equation}\label{eq:cp-cq}
 |\beta D-Z|\le(u+13u^2)|Z|.
\end{equation}
Moreover, there exist real $\delta_s,\delta_d$, each of magnitude at most
$u$, such that
\begin{equation}\label{eq:cp-cq-factors}
 D\beta=Z(1+\delta_s)(1+\delta_d).
\end{equation}
\end{cplemma}
\begin{proof}
Write $q_0=(z_\hi/d_\hi)(1+\delta_0)$, with $|\delta_0|\le u$, for the first
quotient in \eqref{eq:cq-main}, let $r$ and $t$ be the two FMA residuals computed
there, and put
\[
 r_0=z_\hi-q_0d_\hi,\quad t_0=z_\lo-q_0d_\lo,\quad
 R=Z-q_0D=r_0+t_0,\quad \epsilon=(r+t)-R.
\]
The pair invariant and $u\le1/512$ give
\[
 |D/d_\hi|\le101/100,\quad |d_\lo/d_\hi|\le(101/100)u,
 \quad |z_\hi|,|q_0D|\le(101/100)|Z|.
\]
Consequently $|r_0|+|t_0|\le(151/50)u|Z|$ and
$|\epsilon|\le(151/50)u^2|Z|$. Let $\lambda$ be the product of the
rounding factors in the residual sum and correction division. Then
$|\lambda|\le101/100$ and $|\lambda-1|\le(201/100)u$.
Before the final rounding the quotient is
$b_*=q_0+\lambda(R+\epsilon)/d_\hi$, and exact algebra gives
\[
 b_*D-Z=R\frac{d_\lo}{d_\hi}
       +\bigl((\lambda-1)R+\lambda\epsilon\bigr)\frac D{d_\hi}.
\]
Thus $|b_*D-Z|\le C_0u^2|Z|$, where
$C_0=(151/50)(101/100)(201/50)$ and $(1+1/512)C_0<13$.
The last rounding proves \eqref{eq:cp-cq}. In particular a zero numerator
produces zero. To prove the factorization, proceed as follows.
For $Z\ne0$, set $\theta=(D\beta-Z)/Z$, $\delta_s=\theta/2$,
$\delta_d=\theta/(2+\theta)$. Since $|\theta|\le3u/2$, these factors
have the required bounds; for $Z=0$ choose both zero.

\end{proof}

\subsection{Error of one rotation}\label{sec:complete-local}
For positive weights $f,g$, define
\[
 \mathcal E_{f,g}(v,w)=v^2/f+w^2/g,\qquad \rho=(1-u)^{-2}.
\]
We call $(v/\sqrt f,w/\sqrt g)^T$ the scaled vector of the entries $v,w$ with
weights $f,g$. These square roots are
used only in the proof. For the ordinary branch, let $f',g'$ be the computed
new weights before any power-of-two row rescaling and define the exact matrix
\begin{equation}\label{eq:cp-map}
 G=\operatorname{diag}(f',g')^{-1/2}
 \begin{pmatrix}1&\alpha\\-\beta&1\end{pmatrix}
 \operatorname{diag}(f,g)^{1/2}.
\end{equation}
The coefficients here are the computed coefficients. Their errors are
included in this common map, which is fixed before updating any column or
RHS.

\begin{cplemma}[Common map and matrix-column defects]\label{lem:cp-local}
For positive weights in $\mathbb F$ and $u<1$, the map $G$ of
\eqref{eq:cp-map}, and its exchanged counterpart, are invertible and satisfy
\begin{equation}\label{eq:cp-map-bounds}
 \|G\|_2\le\rho,\qquad \|G^{-1}\|_2\le\rho.
\end{equation}

Suppose the diagonal pairs satisfy \eqref{eq:cp-small-low}
and the row weights are positive.
For the scaled entries $x$ of a column in the two rows and their computed values $\widehat x$,
write $d=\widehat x-Gx$. The following bounds hold for $u\le1/512$:
\begin{equation}\label{eq:cp-three-charges}
 \|d\|_2\le\rho u q\|x\|_2,\qquad
 q=\begin{cases}
 1,&\text{other columns},\\
 1+14u,&\text{pivot column},\\
 1+8u,&\text{column of the second row's diagonal}.
 \end{cases}
\end{equation}

Under the hypotheses of Theorem~\ref{thm:main}, $u\le1/512$ by
Lemma~\ref{lem:cp-envelopes}.
\end{cplemma}
\begin{proof}
\emph{Common map.}
For the ordinary branch, write
\[
 \alpha=\tau(f/g)\beta,\quad s=1+\tau(f/g)\beta^2,
 \quad f'=fsd_1,\quad g'=gsd_2.
\]
Each of $\tau,d_1,d_2$ is a product of two rounding factors, so all three
belong to $[\rho^{-1},\rho]$. Put
$X=v^2/f$, $Y=w^2/g$, $Q_1=(v+\alpha w)^2/f$ and
$Q_2=(w-\beta v)^2/g$. Cancellation of cross terms gives
\[
 Q_1+\tau Q_2=s(X+\tau Y).
\]
Comparing separately $\tau\ge1$ and $\tau\le1$ yields
$\rho^{-1}(X+Y)\le(Q_1+Q_2)/s\le\rho(X+Y)$.
Division by $d_1,d_2$ therefore proves
\begin{equation}\label{eq:cp-energy}
 (1-u)^4\mathcal E_{f,g}(v,w)
 \le\mathcal E_{f',g'}(v+\alpha w,w-\beta v)
 \le(1-u)^{-4}\mathcal E_{f,g}(v,w).
\end{equation}
The determinant of the stored map is $s>0$, so the lower bound also
proves the inverse estimate. Since $\alpha\beta\ge0$, monotonicity of
rounding gives $h=\FMA(\alpha,\beta,1)\ge1$ in Algorithm~\ref{alg:general},
and hence positive new weights.

In the exchanged branch the stored map is
$\left(\begin{smallmatrix}\alpha&1\\-1&\beta\end{smallmatrix}\right)$;
apply the preceding argument to $(w,v)$ with old weights $(g,f)$ and
reverse the sign of the second exact output. This proves the same energy
bounds. Estimates of rounded outputs below are applied to the exchanged
formulas of Algorithm~\ref{alg:general} as written, without commuting a sign
through rounding.

Two consequences will be useful. In the ordinary branch set
$B_1=|v|+|\alpha||w|$, $B_2=|w|+|\beta||v|$. Choosing the input signs
to align either output and using \eqref{eq:cp-energy} gives
\begin{equation}\label{eq:cp-row-budgets}
 B_1^2/f'\le\rho^2\mathcal E_{f,g}(v,w),\qquad
 B_2^2/g'\le\rho^2\mathcal E_{f,g}(v,w).
\end{equation}
The exchanged versions use $B_1=|w|+|\alpha||v|$ and
$B_2=|v|+|\beta||w|$. The product-only part of either map has
operator norm at most $\rho$: each column has at most one nonzero entry,
these entries occupy distinct rows, and each is bounded by the norm of
the corresponding column of $G$.

\emph{Column defects.}
For an ordinary column each FMA has error at most $u$ times its exact
target. Summing the two squared errors after division by the computed new
weights gives $\|d\|_2\le u\|Gx\|_2\le\rho u\|x\|_2$.

For the pivot column, the upper represented output has error at most
$7u^2B_1$ by \eqref{eq:cp-cma}. The lower output is forced to zero;
\eqref{eq:cp-cq} bounds its defect by $(u+13u^2)$ times the numerator
magnitude. Its new weight is at least $(1-u)^4$ times that numerator
row's old weight. By \eqref{eq:cp-row-budgets}, the squared scaled
defect is at most
$\rho^2\{49u^4+(u+13u^2)^2\}\|x\|_2^2$. The required comparison is
\[
 ((1+14u)u)^2-49u^4-(u+13u^2)^2=u^3(2-22u)\ge0.
\]
For the column of the second row's diagonal, the top output discards its low component
after normalization, whereas the bottom output retains it. Their scalar
errors are bounded by $\{u+7u^2(1+u)\}B_1$ and $7u^2B_2$.
Using \eqref{eq:cp-row-budgets}, the remaining comparison is
\[
 ((1+8u)u)^2-\{u+7u^2(1+u)\}^2-49u^4
 =u^3(2-48u-98u^2-49u^3)\ge0.
\]
The last polynomial is decreasing on $[0,1/512]$ and positive at its
right endpoint. Both arguments apply to the exchanged calls with their
own old operands and weights. A skipped rotation has zero defect.
\end{proof}

\begin{cplemma}[Deferred RHS updates]\label{lem:cp-rhs-local}
Let the old right-hand-side pairs lie in $\mathbb F^2$. They need not satisfy
\eqref{eq:cp-small-low}. Let $y_\hi,y_\lo$ be their scaled high and low vectors on the
active rows and $y_\hi^+,y_\lo^+$ the outputs. Put
\[
 \beta_R=u(2+u),\qquad r_R=\rho(1+u)^2,
 \quad\Delta=y_\hi^+-Gy_\hi,\quad
 \epsilon=(y_\hi^++y_\lo^+)-G(y_\hi+y_\lo).
\]
The $\CMA$ updates of Algorithm~\ref{alg:general} satisfy
\begin{align}
 \|\Delta\|_2&\le\rho\beta_R\|y_\hi\|_2,
 &\|\epsilon\|_2&\le\rho\beta_R(\beta_R\|y_\hi\|_2+\|y_\lo\|_2),
 \label{eq:cp-rhs-defect}\\
 \|y_\hi^+\|_2&\le r_R\|y_\hi\|_2,
 &\|y_\lo^+\|_2&\le r_R(\|y_\lo\|_2+\beta_R\|y_\hi\|_2).
 \label{eq:cp-rhs-growth}
\end{align}
\end{cplemma}
\begin{proof}
Let $\delta_p$ denote the high-product rounding
errors in scaled form. The product-only bound gives
$\|\delta_p\|_2\le u\rho\|y_\hi\|_2$. The subsequent high additions have
error at most $u\|Gy_\hi+\delta_p\|_2$, proving the bound on $\Delta$.
The exact $\operatorname{TwoProduct}$ and $\FS$ residuals sum to $-\Delta$ in scaled
form. Rounding their stored sum gives $-\Delta+\delta_q$, with
$\|\delta_q\|_2\le u\|\Delta\|_2$. The low-tail FMAs give
$Gy_\lo+\delta_t$, where $\|\delta_t\|_2\le u\rho\|y_\lo\|_2$.
The last addition contributes at most
$u(1+u)(\|\Delta\|_2+\rho\|y_\lo\|_2)$.
Thus $\Delta$ cancels in the represented output, leaving precisely the
three correction-rounding errors, and proves \eqref{eq:cp-rhs-defect}.
Finally $y_\lo^+=Gy_\lo-\Delta+\epsilon$ proves
\eqref{eq:cp-rhs-growth}. All rounding here is on stored words; division
by square roots is only applied to the resulting error inequalities.

\end{proof}

\begin{cplemma}[Elimination invariants]\label{lem:cp-invariants}
Starting from input in $\mathbb F$, zero diagonal lows, and positive weights,
every reached diagonal pair satisfies \eqref{eq:cp-small-low}, all weights
remain positive, and every division in elimination is defined. Power-of-two
row rescaling preserves the scaled state and these invariants.
\end{cplemma}
\begin{proof}
Initially all diagonal lows vanish. Every changed diagonal is a normalized
CMA output, so \eqref{eq:cp-small-low} propagates. A selected CQ divisor
has nonzero high component: the ordinary branch checks it explicitly,
and the exchanged branch uses the nonzero entry being eliminated. Weight divisions
have positive divisors. Elimination is therefore defined without assuming
that its terminal diagonal is nonzero. Power-of-two row rescaling replaces a row
entry $v$ by $2^kv$ and its weight $f$ by $2^{2k}f$; since
\[
 \frac{2^kv}{\sqrt{2^{2k}f}}=\frac v{\sqrt f},
\]
it changes neither the scaled state nor any defect. It also preserves
\eqref{eq:cp-small-low} and membership in $\mathbb F$.

\end{proof}

\subsection{Layer order and accumulation coefficients}\label{sec:complete-layers}
\begin{cplemma}[Layer decomposition and coefficient sum]\label{lem:cp-layers}
Let $n\ge2$ and $u\le1/512$. The serial elimination can be grouped into
$L=2n-3$ layers of rotations on disjoint pairs of rows, indexed by
$t=1,\ldots,L$, without changing its output. Let $v_{t,k}$ be the scaled
column $k$ before layer $t$, with $v_{L+1,k}$ the terminal column. Then
\begin{equation}\label{eq:cp-layer-transition}
 v_{t+1,k}=G_tv_{t,k}+d_{t,k},\quad
 \|G_t\|_2,\|G_t^{-1}\|_2\le\rho,\quad
 \|d_{t,k}\|_2\le\rho u q_{t,k}\|v_{t,k}\|_2,
\end{equation}
with nonnegative coefficients satisfying
\[
 q_{t,k}\le10/7,\qquad
 \sum_{t=1}^{L}q_{t,k}\le L+(8n-2)u.
\]
If $(8n-2)u\le3/7$, which holds under the hypotheses of
Theorem~\ref{thm:main} by Lemma~\ref{lem:cp-envelopes}, the sum is at most
$L+3/7$.
\end{cplemma}
\begin{proof}
Use one-based row indices and assign the rotation $(j,i)$, which eliminates
$V_{ij}$, the rank $t=j+i-2$.
The ranks range from $1$ to $L$, where $L=2n-3$.
Rotations of equal rank act on disjoint rows. On row $k$, the rotations
$(j,k)$ that eliminate entries of row $k$ occur in increasing $j$, followed by
the rotations $(k,i)$ that use row $k$ as pivot row, in increasing $i$; their
ranks increase in this same order. Sorting by rank thus
preserves every shared-row dependency. Rotations on disjoint rows commute on
their complete states, including lows, weights, and RHS pairs, so the layered
execution is the same arithmetic program.

For disjoint pair defects with $\|d_r\|_2\le\varepsilon\|v_r\|_2$,
\[
 \Bigl\|\bigoplus_r d_r\Bigr\|_2^2
 =\sum_r\|d_r\|_2^2\le\varepsilon^2\sum_r\|v_r\|_2^2.
\]
Thus no number-of-pairs factor is introduced. For the right-hand-side bound,
which has two sources, use the triangle inequality on the vectors of pair norms:
$\|(\beta_R H_r+Q_r)_r\|_2\le\beta_R\|(H_r)_r\|_2+\|(Q_r)_r\|_2$.

Let $G_t$ be the common map of layer $t$ on all rows. Then
Lemma~\ref{lem:cp-local} and disjoint aggregation give
\eqref{eq:cp-layer-transition}.
Here $q_{t,k}$ is one for $1\le t\le D_k$, where the column's
active lifetime is
\[
 D_k=\begin{cases}n+k-2,&k<n,\\L,&k=n.\end{cases}
\]
To this we add $14u$ for $2k-1\le t<n+k-1$ and $8u$ for $k-1\le t<2k-2$.
For $k=1$ the latter interval is empty. These are precisely the ranks of the
rotations with $k=j$ and with $k=i$, of lengths $p_k=n-k$ and $s_k=k-1$.
Earlier columns are zero on every active pair. Indeed, let $c<j$. The
rotations $(c,j)$ and $(c,i)$, which annihilate the entries of column $c$ in
rows $j$ and $i$, have smaller rank than $(j,i)$. Every later rotation on
either row has pivot index larger than $c$, so by induction on ranks it acts
on two rows whose entries in column $c$ are already zero, and it leaves them
zero. After $D_k$ no new defect is created in column $k$.

For $u\le1/512$, the two exceptional intervals are disjoint and
$0\le q_{t,k}\le10/7$. Furthermore,
\begin{equation}\label{eq:cp-charge-sum}
 \sum_{t=1}^{L}q_{t,k}=D_k+14p_ku+8s_ku\le L+(8n-2)u.
\end{equation}
For $p_k\ge1$, subtracting the right side leaves
$(p_k-1)(6u-1)\le0$; for $p_k=0$ the assertion is immediate.
If $(8n-2)u\le3/7$, this gives $\sum_tq_{t,k}\le L+3/7$.
\end{proof}

\subsection{Explicit bounds under the theorem hypotheses}\label{sec:complete-closure}
The accumulation and back-substitution arguments are given in the proof
of Section~\ref{sec:full-proof}, in \eqref{eq:main-elimination}--\eqref{eq:main-triangular}.
The following lemma supplies their numerical conditions and bounds the
coefficients appearing there directly by the constants in the theorem.

\begin{cplemma}[Scalar bounds for the complete solve]\label{lem:cp-envelopes}
Suppose $n\ge2$, $u=2^{-p}$, $K\ge\sqrt n$, and $t_*=4nuK<1$.
Assume either $n\ge32$ or $u\le1/1024$. Set $L=2n-3$ and
\[
 \rho=(1-u)^{-2},\quad \omega=\rho^2(1+10u/7),\quad
 \beta_R=u(2+u),\quad r_R=\rho(1+u)^2,
\]
\[
 \mu=\left(L+\frac37\right)u\rho^2\omega^{L-1},\quad
 \Gamma=\omega^L,\quad \gamma_3=\frac{3u}{1-3u}.
\]
Let $a=2n+3/7$, $d=(76n-93)/7$, and let $\eta_A,\eta_b$ be as in
Theorem~\ref{thm:main}. Then
\[
 u\le1/512,\qquad 6nu<1,\qquad (8n-2)u\le3/7,\qquad du<1,
\]
and
\begin{align}
 \mu+\gamma_3\Gamma&\le\eta_A,
 &\rho^2\beta_R^2(\rho r_R)^{L-1}\frac{L(L+1)}2&\le \eta_b,
 \label{eq:cp-envelopes}\\
 \eta_A K+(1-t_*)\eta_bK&\le t_*,
 &\eta_A K&<1.\label{eq:cp-joint}
\end{align}
\end{cplemma}
\begin{proof}
\emph{Numerical conditions.}
Write $c=12n-20=6L-2$. First suppose $n\ge32$.
Then $K\ge\sqrt n\ge28/5$, and $4nuK<1$ implies
\[
 u<1/512,\qquad 6nu<1,\qquad
 (8n-2)u<2/K\le5/14<3/7.
\]
Furthermore,
\[
 d\le\frac{76}{7}n<4nK,\qquad
 c\le12n\le\frac{12}{5}nK.
\]
Thus $du<1$ and $cu<3/5$.
For $2\le n\le31$, the hypothesis $u\le1/1024$ instead gives
\[
 du\le\frac{2263}{7168}<1,\quad cu\le\frac{11}{32}<\frac35,
 \quad6nu\le\frac{93}{512}<1,\quad
 (8n-2)u\le\frac{123}{512}<\frac37.
\]
In both cases all the stated numerical conditions hold, along with
$cu\le3/5$.

\emph{Perturbation coefficients.}
For nonnegative factors, reciprocal bounds add: if factors have upper
bounds $(1-b_i u)^{-1}$ and $(\sum_i b_i)u<1$, their product is at most
$(1-(\sum_i b_i)u)^{-1}$. This follows from
$1-(b_1+b_2)u\le(1-b_1u)(1-b_2u)$ and induction.
By Bernoulli's inequalities, the factors $\rho^2$ and $1+10u/7$
contribute $4$ and $10/7$, respectively, to this bound.
Since $d=(38/7)L+3$, both $\rho^2\omega^{L-1}$ and
$\Gamma/(1-3u)$ are bounded by $(1-du)^{-1}$.
Using $L+3/7+3=a$ gives
\[
 \mu+\gamma_3\Gamma\le\frac{(L+3/7+3)u}{1-du}=\eta_A.
\]

For the RHS coefficient, set $F_0=\rho^2(\rho r_R)^{L-1}$ and
$P_*(z)=(12/5)z^2+(9/2)z$.
The factor $\rho r_R=\rho^2(1+u)^2$ contributes $6$ to the
reciprocal bound, so $F_0\le(1-cu)^{-1}$.
Since $u\le1/12$, we have $(2+u)^2/2\le12/5$, and hence
\[
 \rho^2\beta_R^2(\rho r_R)^{L-1}\frac{L(L+1)}2
 =u^2F_0\frac{(2+u)^2L(L+1)}2
 \le\frac{u^2P_*(L)}{1-cu}.
\]
Also
\[
 d-\frac{19}{21}c=\frac{101}{21}>0,\qquad
 \frac{1-du}{1-cu}\le\frac87.
\]
For the second inequality, cross multiplication reduces it to
$(8c-7d)u\le1$, which follows from
$8c-7d\le(5/3)c$ and $cu\le3/5$.
Finally,
\[
 2nd-\frac87P_*(L)
 =\frac{376(n-2)^2+1366(n-2)+904}{35}\ge0.
\]
These inequalities bound the RHS coefficient by $2ndu^2/(1-du)=\eta_b$.

\emph{Forward-error comparison.}
For $n\ge32$,
\[
 4nK-d-aK
 =\left(2n-\frac37\right)\left(K-\frac{28}{5}\right)
   +\frac{12n+381}{35}>0.
\]
Since $2nuK=t_*/2<1$, we have $\eta_bK\le du/(1-du)$, and therefore
\[
 \eta_A K+(1-t_*)\eta_bK
 \le\frac{auK+(1-t_*)du}{1-du}\le t_*.
\]
The last inequality is equivalent to $auK+du\le t_*$, which follows
from $aK+d\le4nK$.

For $2\le n\le31$, the hypothesis $u\le1/1024$ gives
\[
 4n-a-6ndu
 \ge\frac{-456n^2+14894n-3072}{7168}>0,
\]
because the numerator equals $20426+(31-n)(456n-758)$.
Thus $a+6ndu<4n$, which gives
\[
 \eta_A+\eta_b=\frac{u(a+2ndu)}{1-du}\le4nu.
\]
Consequently $\eta_A K+(1-t_*)\eta_bK\le(\eta_A+\eta_b)K\le t_*$ also in this case.
Finally, nonnegativity of $\eta_b$ and $1-t_*$ gives $\eta_A K\le t_*<1$.
\end{proof}

\subsection{Optional exact input preparation}\label{sec:complete-preparation}
Let $P$ be a permutation matrix and $\sigma=2^k$, and suppose
$B=\sigma AP$ and $b'=\sigma b$ are formed exactly. If the computed
solution satisfies $(B+E_B)\widehat y=b'+e_{b'}$, set
\[
 \widehat x=P\widehat y,\qquad
 \Delta A=\sigma^{-1}E_BP^T,\qquad \Delta b=\sigma^{-1}e_{b'}.
\]
Then $(A+\Delta A)\widehat x=b+\Delta b$. Orthogonality of $P$ gives
\[
 \frac{\|\Delta A\|_F}{\|A\|_F}
 =\frac{\|E_B\|_F}{\|B\|_F},\qquad
 \frac{\|\Delta b\|_2}{\|b\|_2}
 =\frac{\|e_{b'}\|_2}{\|b'\|_2},\qquad
 \|B^{-1}\|_2\|B\|_F=K.
\]
The exact solution is $y=P^Tx$, so the relative solution error is also
unchanged. Thus the backward- and forward-error bounds transfer directly
to the original system. Permutation rearranges stored words, and exact
power-of-two scaling introduces no additional error.

\end{document}